\documentclass[preprint,12pt]{elsarticle}
\usepackage[a4paper,top=2cm,bottom=2cm,left=2.5cm,right=2.5cm,marginparwidth=1.75cm]{geometry}
\usepackage{nicefrac}

\usepackage{placeins} 

\usepackage{graphicx}
\usepackage{subcaption}
\usepackage[percent]{overpic}
\usepackage{tikz}
\usetikzlibrary{shapes.geometric, arrows}
\usepackage{pgfplots}

\newcommand{\avg}[1]{{\left\{\!\!\left\{#1\right\}\!\!\right\}}}
\newcommand{\jump}[1]{{\left[\!\left[#1\right]\!\right]}}
 
\newcommand{\ve}[1]{\text{$\boldsymbol{#1}$}} 
\newcommand{\grad}{{\nabla}}

\renewcommand{\div}{\nabla\cdot}
\newcommand{\id}{\mathbb{I}}
\newcommand{\abs}[1]{\lvert#1\rvert}
\newcommand{\COMMENTBL}[1]{}
\newcommand{\convectiveterm}[2]{\left(#2\cdot \nabla\right)#1} 
\newcommand{\central}[1]{\{\!\{#1\}\!\}}

\usepackage{amssymb}
\usepackage{amsmath, mathtools}
\usepackage[dvipsnames]{xcolor}
\usepackage{amsthm}
\usepackage{algorithm}
\usepackage[noEnd=true,endLComment=]{algpseudocodex}
\theoremstyle{remark}
\newtheorem*{remark}{\textbf{Remark}}
\usepackage[shortlabels]{enumitem}
\usepackage{nicefrac}
\usepackage{url}
\usepackage[colorlinks=true,linkcolor=blue,citecolor=blue,urlcolor=blue]{hyperref}
\usepackage{multirow}

\begin{document}

\begin{frontmatter}



\title{Robust $H(\mathrm{div})$-Conforming Splitting Schemes for the Incompressible Navier--Stokes Equations}

\author[RUB]{Natalia Nebulishvili\fnref{equal}\corref{corresponding}}
\author[TUM]{Dominik T. Still\fnref{equal}}
\author[RUB]{Katharina Kormann}
\author[RUB]{Martin Kronbichler}
\author[TUM]{Wolfgang A. Wall}
\author[TUG,ODEN]{Richard Schussnig}

\fntext[equal]{These authors contributed equally to this work.}
\cortext[corresponding]{Corresponding author e-mail: \texttt{natalia.nebulishvili@ruhr-uni-bochum.de}}

\affiliation[RUB]{organization={Faculty of Mathematics, Ruhr-University Bochum},
            addressline={Universitätsstraße 150}, 
            city={Bochum},
            postcode={44801}, 
            state={North Rhine-Westphalia},
            country={Germany}}
\affiliation[TUM]{organization={Institute for Computational Mechanics, Technical University of Munich},
            addressline={Bolzmannstraße 15}, 
            city={Garching b. München},
            postcode={85748}, 
            state={Bavaria},
            country={Germany}}
\affiliation[TUG]{organization={Institute of Biomechanics, Graz University of Technology},
            addressline={Stremayrgasse 16/2}, 
            city={Graz},
            postcode={8010}, 
            state={Styria},
            country={Austria}}
\affiliation[ODEN]{organization={Oden Institute for Computational Engineering and Sciences, University of Texas at Austin},
            addressline={201 E. 24th Street}, 
            city={Austin},
            postcode={78712}, 
            state={Texas},
            country={United States}}
            
\begin{abstract}
  This work establishes a higher-order $H(\mathrm{div})$-conforming consistent
  splitting method for the incompressible Navier--Stokes equations. The
  formulation combines Raviart--Thomas finite elements for the velocity
  with a discontinuous pressure approximation, and decouples the Navier--Stokes system.
  The resulting scheme allows for consecutive solution of the momentum and pressure updates,
  avoiding a saddle-point system with a minimal number of steps, features consistent
  boundary conditions, and offers efficient linearization variants. Compared to projection schemes,
  no splitting error is observed, allowing for arbitrarily high-order time integration.
  The $H(\mathrm{div})$-conforming approach shows good energy
  conservation properties, and yields less degrees of freedom than
  related $L^2$-conforming method of comparable order
  using the same number of cells.

  Numerical experiments with an analytical solution demonstrate the expected
  spatial convergence rates and temporal convergence up to third order, decreasing
  divergence errors under time-step refinement, and robustness under mesh
  deformation. Benchmark problems, such as the 3D Taylor--Green vortex
  and the Orr--Sommerfeld
  stability problem, are utilized to further assess the method for transitional
  flows and the evolution of small perturbations.
\end{abstract}


\end{frontmatter}



\section{Introduction}
\label{sec:introduction}

The numerical prediction of incompressible flows requires robust and accurate
methods. The numerical approximation becomes increasingly
challenging for convection-dominated flows, where poor
resolution and inadequate numerical dissipation can spoil turbulent statistics.
High-order finite element methods offer improved accuracy per degree of freedom (DoF),
but their performance in real-world applications depends on the interaction
between the spatial and temporal discretizations and the related algebraic systems
to be solved. 

In a velocity-pressure formulation of the incompressible Navier--Stokes equations, the pressure acts as a Lagrange multiplier to enforce the divergence constraint. Hence, the velocity and pressure
spaces must be suitably chosen~\cite{Boffi2013, John2016}. Implicit time
stepping then leads to a saddle-point problem, for which effective preconditioning
is a topic of ongoing research. Established methods focus on the
approximation of the Schur complement and its inverse, including pressure mass and
Poisson operators~\cite{Cahouet1988},
pressure convection--diffusion preconditioners~\cite{Elman2014}, and
augmented-Lagrangian techniques~\cite{Benzi2006,Heister2013,Benzi2026}. The efficiency of these methods strongly depends on the flow regime, governing the faithful
approximation of the Schur complement, and effective solvers for the individual
blocks.

To avoid these performance and practicability challenges, projection and splitting methods that decouple the
problem into separate velocity and pressure steps have been developed.
The most relevant examples are the rotational pressure-correction
schemes~\cite{Timmermans1996,Guermond2003rotational} and the high-order splitting
scheme of \citet{Karniadakis1991}, see \citet{Guermond2006} for an overview.
The main benefit of these schemes is the more straight-forward construction of optimal-complexity solvers and preconditioners compared to the saddle-point
system. However, retaining structural properties is non-trivial and splitting errors can arise, like unphysical boundary
conditions that cause numerical boundary layers \cite{Guermond2006}.
Moreover, decoupling alone does not remove
all compatibility requirements on the discrete velocity and pressure spaces \cite{Guermond1998}, as
demonstrated for high-order discontinuous Galerkin (DG) projection methods~\cite{Fehn2017}.

Consistent splitting methods derive the pressure Poisson equation (PPE) and
suitable boundary conditions directly from a coupled system.
Relevant developments in this regard include the formulations of
\citet{Guermond2003consistent}, the pressure-explicit method of
\citet{Johnston2004}, and the treatment of general Neumann boundaries by
\citet{Liu2009},  with further pressure-approximation
results presented in~\cite{Liu2010}. While the momentum equation
is considered in its natural form, incompressibility is enforced implicitly via a PPE.
Its boundary conditions are derived from the momentum equation, which avoids imposing
an artificial pressure boundary condition. More recent developments involve, for example, i) 
pressure-Poisson approaches with high-order implicit--explicit Runge--Kutta
integration~\cite{Rosales2021}, ii) formulations of the convective term and related trade-offs
with respect to stability, accuracy, and computational cost
\cite{Wuestenberg2027}, and iii) extensions to more
complex flow models, including non-Newtonian fluids~\cite{Pacheco2021_c,
Schussnig2025b}, multiphase flows~\cite{Pacheco2022_a}, and fluid--structure
interaction~\cite{Schussnig2021_d}.

The spatial discretization is
typically chosen independently of the coupled, splitting, or projection approach.
One family of spatial discretizations comprises DG schemes,
which combine element-local polynomial shape functions with numerical fluxes to
couple neighboring elements~\cite{Hesthaven2007}. Their application to
projection methods for incompressible flow requires special care~\cite{Fehn2017}.
An attractive spatial discretization is to use a stable velocity--pressure pair where the velocity space is additionally
$H(\mathrm{div})$-conforming, such that the divergence of the velocity
lies in the pressure space. In this case, a pointwise divergence-free velocity field might be
obtained. \citet{Cockburn2007} developed
DG discretizations based on this concept, yielding local conservation and
energy-stability.

Pointwise divergence-free velocity approximation is closely related to pressure
robustness. In the continuous equations, a gradient force can be absorbed into the
pressure without changing the velocity, given suitable boundary data.
\citet{SchroederLube2018} analyzed pressure- and Reynolds-semi-robustness
for the time-dependent Oseen problem, and \citet{Schroeder2018} further examined
robust error estimates for incompressible flow discretizations.

Alternatively, \citet{Krank2017} used consistent divergence and normal-continuity
penalty terms in an $L^2$-conforming setting. The relation between weak imposition
of $H(\mathrm{div})$-conformity and exactly divergence-free methods was further
investigated by \citet{Akbas2018}.
A direct comparison
demonstrated that both methods can deliver high-quality approximations in
under-resolved turbulent flow \cite{Fehn2019Hdiv}. This comparison motivates the study of
$H(\mathrm{div})$-conforming velocity approximation
combined with different means of enforcing the incompressibility constraint in splitting methods.

Raviart--Thomas spaces provide a standard construction of
$H(\mathrm{div})$-conforming discrete spaces,
with normal continuity preserved under the contravariant Piola
transformation~\cite{Boffi2013}.
 \citet{Lehrenfeld2016} subsequently combined an
$H(\mathrm{div})$-conforming velocity space with a high-order hybrid
DG formulation for unsteady incompressible flow, also achieving pointwise
divergence-free velocity fields. However, a velocity space in
$H(\mathrm{div})$ alone does not directly imply pointwise divergence-free velocity
fields for the fully discrete scheme, in particular in the context of splitting schemes.

Several works considered splitting/projection schemes with $H(\mathrm{div})$
conformity or reconstruction. \citet{Lehrenfeld2016} adopted
an operator splitting technique, leading to a transport problem and an unsteady
Stokes problem per time step, with the latter designed to enforces a pointwise divergence-free
velocity field. \citet{Piatkowski2018} reconstructed the
pressure correction in $H(\mathrm{div})$ within a
pressure-correction scheme, satisfying the discrete continuity equation.
\citet{PiatkowskiBastian2019} employed Raviart--Thomas elements and reconstructed
the complete Helmholtz flux, yielding a pointwise divergence-free
projected velocity. These works demonstrate that operator splitting and projection
methods can recover pointwise divergence-free solutions, motivating investigation of 
the properties of splitting schemes in this regard.

In this work, we develop an $H(\mathrm{div})$-conforming DG consistent splitting
method building on the $L^2$-conforming method of \citet{still2026}, exploiting the additional robustness by the improved function spaces. Using
Raviart--Thomas elements and a discontinuous pressure approximation, normal
continuity is embedded into the discrete function space, obviating
normal-continuity penalty terms. The second-order operators are
discretized via the symmetric interior penalty Galerkin (SIPG)
method~\cite{Arnold1982, Arnold2000, Arnold2002}, and convection is
treated linearly implicit in time with a non-conforming upwind discretization. The algorithm preserves the sequential pressure
and momentum updates of related formulations~\cite{Liu2009, still2026}.

The paper is organized as follows. Sec.~\ref{sec:continuous_problem}
introduces the continuous problem
and the consistent splitting scheme.
Secs.~\ref{sec:discretization_in_time} and~\ref{sec:spatial_discretization}
present the
temporal and spatial discretizations, respectively.
Section~\ref{sec:numerical_results} focuses on the
accuracy, robustness, and mass-conservation properties of the scheme, including
spatial and temporal convergence studies.
Additionally, the three-dimensional Taylor--Green vortex
and the Orr--Sommerfeld stability problems assess the method for
transitional flow and the evolution of small perturbations.
Section~\ref{sec:conclusion} provides concluding remarks.

\section{Continuous Problem}
\label{sec:continuous_problem}
\subsection{Navier--Stokes Equations for Incompressible Flow}
We consider the Navier--Stokes equations, describing the incompressible flow in a bounded domain $\Omega\subset\mathbb{R}^d$ ($d=2,3$). The corresponding initial boundary value problem is
\begin{equation}
    \begin{aligned}
        \frac{\partial \ve{u}}{\partial t} + (\ve{u} \cdot \nabla) \ve{u} - \nu \Delta \ve{u}  + \nabla p &= \ve{f} &&\text{ in } \Omega \times (0,T] ,\\
        \nabla\cdot\ve{u} &= 0 &&\text{ in } \Omega\times [0,T],\\
        \ve{u} &= \ve{g} &&\text{ on } \Gamma_D \times [0,T],\\
    (\nu \grad\ve{u} - p \id) \ve{n} &= \ve{h} &&\text{ on } \Gamma_N \times [0,T],\\
    \ve{u}(\ve{x},0) &= \ve{u}_0(\ve{x})&&\text{ in } \Omega,
    \end{aligned}
    \label{eq:NavierStokes}
\end{equation}
where $\ve{u}$ is the velocity field, $p$ corresponds to the pressure, $\nu$ is the kinematic viscosity, $\ve{f}$ denotes the external body force, and $\ve{u}_0$ is a given initial condition satisfying $\div{\mathbf{u}} = 0$.  $\Gamma_D$ and $\Gamma_N$ represent the two non-overlapping parts of the boundary $\partial\Omega$ with $\Gamma \coloneqq \partial\Omega = \Gamma_D \cup \Gamma_N$. The two functions $\ve{g}$ and $\ve{h}$ provide the boundary data on the Dirichlet and Neumann  parts of the boundary, respectively.  
\subsection{Consistent Splitting Formulation}
\label{sec:splitting_scheme_idea}
The standard discretization of Navier--Stokes equations leads to a coupled system of saddle-point 
structure~\cite{Boffi2013}. We instead focus on a consistent splitting 
method, proposed by Liu  \cite{Liu2009}. This method allows us to solve the system 
without any auxiliary intermediate fields required by most higher-order accurate projection
schemes~\cite{Guermond2006}. The original Navier--Stokes system~\eqref{eq:NavierStokes} is replaced by an equivalent form, which allows separating velocity and pressure variables. As derived in \cite{Johnston2004, Liu2009}, the momentum equation remains in its original form while the 
incompressibility condition is substituted by a PPE. The latter is derived from the divergence of the momentum equation, and exploiting $\nabla\cdot\frac{\partial \ve{u}}{\partial t}=0$ together with 
$\nabla\cdot\Delta\ve{u}=0$ under suitable regularity assumptions. Consistent boundary conditions on 
$\Gamma_D$ are also derived from the momentum equation by taking the normal part of the equation and employing 
the identity $\Delta \ve{u} \equiv \nabla(\div \ve{u}) - \nabla \times (\nabla \times \ve{u})$ while taking 
into account the incompressibility condition. The result is then restricted to the Dirichlet part of the 
boundary $\Gamma_D$. The resulting equation is given by
\begin{equation}
    \label{eq:ppe}
    \begin{aligned}
        - \Delta p &= \div(\ve{u} \cdot \nabla \ve{u}) - \div \ve{f} 
        \qquad &&\text{ in } \Omega \times [0,T] ,\\
        \nabla p \cdot \ve{n} &= 
        \left[
            -\frac{\partial \mathbf{g}}{\partial t} - (\mathbf{g} \cdot \nabla) \mathbf{u} + \ve{f}
        \right] \cdot \ve{n} 
        - \nu \nabla \times (\nabla \times \ve{u}) \cdot \ve{n} 
        \qquad &&\text{ on } \Gamma_D \times [0,T].
    \end{aligned}
\end{equation}

\remark{
    The boundary condition $p=g_p$ for the pressure field at $\Gamma_N$ can be directly derived from the 
    original pseudo-traction boundary condition, given in~\eqref{eq:NavierStokes}, by taking the normal 
    component of the equation and keeping $\nu\ve{n}\cdot\left(\nabla\ve{u}\right)\ve{n}$ together with $-\ve{h}\cdot\ve{n}$ on the right-hand side, see~\eqref{eq:ppe_BC_time_discretized}.
}

\section{Discretization in Time}
\label{sec:discretization_in_time}
Time discretization is carried out via backward differentiation formulae (BDF). Similarly to \cite{Liu2009, Pacheco2021_c, still2026}, we employ the extrapolated pressure term on the right-hand side of the momentum equation. To enhance mass conservation, Leray projection is applied to the previous time steps' velocities, see \cite{Liu2009, Pacheco2021_c, still2026}. This leads to a modified 
pressure variable 
$ \hat{p}^{n+1} 
= 
\sum_{i=1}^{J} \beta_i p^{n+1-i}
-
\sum_{i=1}^{J}\frac{\alpha_i}{\Delta t} \phi^{n+1-i}$, 
where the coefficients $\alpha_i$ and 
$\beta_i$, $i=1,\dots,J$,
are suitable time integration and 
extrapolation constants~\cite{Hairer1993}, and $\phi$ is the solution of the following system
\begin{equation}
    \begin{aligned}
         - \nabla \cdot \nabla \phi &=  \nabla \cdot \ve{u}  &&\text{in}~\Omega
         ,
         \\
        \ve{n}\cdot\nabla \phi &= 0
        &&\text{on}~\Gamma_\mathrm{D}
        ,
        \\
        \phi &= 0
        &&
        \text{on}~\Gamma_\mathrm{N}
        .
    \end{aligned}
    \label{eq:leray_projection}
\end{equation}
Taking into account the modified pressure variable $\hat{p}^{n+1}$ results in the modified PPE, with $\hat{p}^{n+1}$ being a consistent approximation of the pressure \cite{Liu2009}. This formulation allows us to solve only one Poisson equation instead of two. The time-discrete modified PPE is then given by
\begin{equation} \label{eq:ppe_time_discretized_leray}
    - \Delta \hat{p}^{n+1} =
				\sum_{i=1}^{J} \beta_i \div (
		\ve{u}^{n+1-i} \cdot \nabla \ve{u}^{n+1-i}) - \nabla \cdot \ve{f}^{n+1}
        - \sum_{i = 1}^{J} \frac{\alpha_i}{\Delta t} \div \ve{u}^{n+1-i}.	
\end{equation}
with consistent boundary conditions
\begin{equation} \label{eq:ppe_BC_time_discretized}
	\begin{aligned}
   \nabla \hat{p}^{n+1} \cdot \ve{n} =  &  \sum_{i=1}^{J} \beta_i
				 \left[ -\convectiveterm{\ve{u}^{n+1-i}}{\ve{g}^{n+1-i}} \right] 
                 + \sum_{i=1}^{J_p} \hat{\beta_i} \left[
					- \nu \nabla \times \left( \nabla \times \ve{u}^{n+1-i} \right) \right] \cdot \ve{n}  \\
				& - \partial_t \ve{g}^{n+1} \cdot \ve{n} + \ve{f}^{n+1} 
                 \cdot \ve{n}
				\quad
				\text{on }\Gamma_\mathrm{D},\\
    g_p^{n+1} = &  \sum_{i=1}^{J}\beta_i\nu\ve{n}\cdot\left(\nabla\ve{u}^{n+1-i}\right)\ve{n} - \ve{h}^{n+1}\cdot\ve{n}
    \quad
				\text{on }\Gamma_\mathrm{N}.
    \end{aligned}
\end{equation}
Note that two distinct extrapolation orders are employed here, $J\text{ and }J_p$. $J_p$ is chosen equal 
to $J$, or as $J_p = J-1$. For higher-order BDFs, setting $J_p=J-1$ is essential in practice to 
obtain appropriate convergence orders.

With the known pressure $\hat{p}^{n+1}$, we update the velocity field $\ve{u}^{n+1}$ at time $t^{n+1}$ by solving 
\begin{equation} \label{eq:momentum_equation_time_discretized}
    \frac{\alpha_0}{\Delta t}
				\ve{u}^{n+1}
				+
				\convectiveterm{\ve{u}^{n+1}}{ \ve{u}^{\star} }
				- \nu
				\div \left( \,  \grad \ve{u}^{n+1}\right)
				=
				\ve{f}^{n+1} 
				+
				\sum_{i=1}^{J}
				\frac{\alpha_i}{\Delta t}
				\ve{u}^{n+1-i}
				-
				\nabla \hat{p}^{n+1},
\end{equation}
where $\alpha_i$, $i=0, \dots, J$, are suitable BDF time integration constants \cite{Hairer1993}.
The convective velocity $\ve{u}^\star$ is chosen as $\ve{u}^\star = \sum_{i=1}^{J}\beta_i \ve{u}^{n+1-i}$
in a linearly implicit fashion. With this formulation, we avoid solving the nonlinear system of equations arising from an implicit formulation and allow larger time steps due to the relaxed CFL condition compared to a fully explicit treatment of the convective term.

The final time marching algorithm consists of two steps: 
\begin{enumerate}[label=\roman*)]
\item Solve the PPE 
(\eqref{eq:ppe_time_discretized_leray} with boundary condition~\eqref{eq:ppe_BC_time_discretized}), 
and 
\item Update the 
velocity field by solving the momentum equation~\eqref{eq:momentum_equation_time_discretized}.
\end{enumerate}

\section{Discretization in Space}
\label{sec:spatial_discretization}
Let a given domain $\Omega$ be approximated by $\Omega_h$ consisting of $N$ non-overlapping
quadrilaterals ($d=2$) or hexahedra ($d=3$), resulting in the decomposition 
$\Omega\approx\Omega_h=\bigcup_{e=1}^N\Omega_e$. 
We define the following spaces for trial and test functions
{
    \edef\savedbaselineskip{\the\baselineskip}
    \footnotesize
    \setlength{\baselineskip}{\savedbaselineskip}
    \begin{equation} \label{eq:function_spaces}
        \begin{aligned}
            \mathcal{V}_h^u &= 
            \biggl\{\, \ve{u}_h \in H(\operatorname{div}; \Omega_h) :\,
             \ve{u}_h\bigl(\ve{x}(\ve{\xi})\bigr)\big|_{\Omega_e}
            = \textbf{P}_{F_e}\widetilde{\ve{u}}_h^{\,e}(\ve{\xi})\big|_{\widetilde{\Omega}_e}
            \in V_{h,e}^u,\, \bigl[\mathbb{P}_{k_u}(\Omega_e)\bigr]^d\subset V_{h,e}^u,\,
            e=1,\dots,N
             \,\biggr\}, \\
            \mathcal{V}_h^p &= 
            \biggl\{\, p_h \in L^2(\Omega_h) :\, 
            p_h\bigl(\ve{x}(\ve{\xi})\bigr)\big|_{\Omega_e}
            = \widetilde{p}_h^{\,e}(\ve{\xi})\big|_{\widetilde{\Omega}_e}
            \in V_{h,e}^p
            = \mathbb{P}_{k_p}(\widetilde{\Omega}_e),\,
            e=1,\dots,N \,\biggr\},
        \end{aligned}
    \end{equation}
}%
with $\ve{x}$ being the spatial coordinate in each element $\Omega_e$ and $\ve{\xi}$ the
reference coordinate defined on the reference element $\widetilde{\Omega}_e$. 
The two coordinates are connected via a diffeomorphism $\ve{F}_e$. The latter is used to 
construct the shape functions for the velocity on each element $\Omega_e$ based on the
\emph{contravariant Piola transformation} $\ve{P}_{F_e}$. It is defined as,
\begin{equation*}
    \ve{P}_{F_e}\widetilde{\ve{u}}_h^{\,e}(\ve{\xi}) = J\ve{F}_e(\ve{\xi})^{-1}D\ve{F}_e(\ve{\xi})\widetilde{\ve{u}}_h(\ve{\xi})
\end{equation*}
where  $D\ve{F}_e(\ve{\xi})$ and $J\ve{F}_e(\ve{\xi})$ are the Jacobian of the mapping $\ve{F}_e$ and the determinant of the Jacobian, respectively.

The space for the pressure variable is discontinuous and for each element the polynomial space consists of the tensor product of polynomials of degree $k_p$ in each direction. For the velocity field, we employ an $H(\operatorname{div})$--conforming space, which ensures continuity of the normal 
component across the element interfaces. In this study, we restrict ourselves to \emph{Raviart--Thomas}
elements of order $k=k_u=k_p$, denoted by $\mathcal{RT}_k$, where k refers to the highest polynomial degree for which the complete vector-valued polynomial space $\bigl(\mathbb{P}_{k}\bigr)^d$ is contained in $\mathcal{RT}_k$.  The resulting space consists of 
polynomials of order $k+1$ in the normal direction and order $k$ in the tangential direction. This choice provides an inf-sup stable velocity--pressure pair \cite{Boffi2013, SchroederLube2018}.

To simplify the notation, we omit the subscript $h$ in the following sections and denote the discrete 
approximations of velocity and pressure by $\ve{u}$ and $p$, respectively, and the corresponding test 
functions by $\ve{v}$ and $q$. We further define the standard average and jump operators for scalar- and 
vector-valued fields across the interior faces,
\begin{gather*}
\avg{(\cdot)} \coloneqq \frac{1}{2}\left((\cdot)_- + (\cdot)_+\right).
\qquad \text{and} \qquad
\jump{(\cdot)} \coloneqq (\cdot)_- - (\cdot)_+
,
\end{gather*}
which are used in the numerical fluxes.
Here, $(\cdot)_-$ represents the quantity on the face of the current element, 
while $(\cdot)_+$ denotes the corresponding quantity on the face of the neighboring element. Note that the mirror principle \cite{Hesthaven2007} is applied to define $(\cdot)_+$ terms at the boundaries, weakly enforcing boundary conditions. 

\subsection{Pressure Poisson Equation}
\label{sec:ppe_discretization}
To obtain the discretization of the PPE in space, we mainly follow \citet{Hesthaven2007}, while the treatment of the right-hand side terms is based on \citet{still2026}.
The primary difference lies in the treatment of the double curl term in~\eqref{eq:ppe_BC_time_discretized}.  We have the following discrete problem: 
find  $\hat{p}^{n+1} \in \mathcal{V}_h^p$ such that
\begin{equation}
    \label{eq:fully_discrete_PPE}
    l_p\left(\hat{p}^{n+1}, q\right) 
    = r_p \left(\ve{u}^{n+1-i}_{i=1,\dots,J}, \ve{f}^{n+1}, \ve{g}^{n+1}, {g}_p^{n+1}, q\right)
    ,
\end{equation}
for all $q\in\mathcal{V}_h^p$ and all elements $\Omega_e \in \Omega_h$. 
The left-hand side of the equation is the result of applying the SIPG method~\cite{Arnold1982, Arnold2000, Arnold2002} to the 
Laplace operator in~\eqref{eq:ppe_time_discretized_leray} and has the following form
\begin{equation}
	\label{eq:pressPoissonWeak_V1}
    \begin{aligned}
    	l_p(\hat{p}^{n+1},q) 
        \coloneqq
        &\left(\nabla \hat{p}^{n+1}, \nabla q\right)_{\Omega_e} \\
        &- \frac{1}{2}\left(\nabla q,\jump{\hat{p}^{n+1}}\ve{n}\right)_{\partial\Omega_e\backslash\Gamma_h} - \left(\nabla q, \hat{p}_-^{n+1}\ve{n}\right)_{\partial\Omega_e\cap\Gamma_N} \\
        &-\left(q, \avg{\nabla \hat{p}^{n+1}}\cdot\ve{n}\right)_{\partial\Omega_e\backslash\Gamma_h}  - \left(q, \nabla \hat{p}_-^{n+1}\cdot\ve{n}\right)_{\partial\Omega_e\cap\Gamma_N} \\
        &+\left(q, \tau\jump{\hat{p}^{n+1}}\right)_{\partial\Omega_e\backslash\Gamma_h}  +\left(q, 2\tau \hat{p}_-^{n+1}\right)_{\partial\Omega_e\cap\Gamma_N},
    \end{aligned}
\end{equation}
where the interior penalty stabilization parameter $\tau$ is chosen according to~\citet{Epshteyn2007}.
The right-hand side $r_p$ includes contributions from the body force $\ve{f}$, a byproduct of integration by parts of the convective term, 
the Leray projection and the inhomogeneous part of the SIPG discretization,
\begin{gather}
    r_p 
    \left(\ve{u}^{n+1-i}_{i=1,\dots,J}, \ve{f}^{n+1}, \ve{g}^{n+1}, {g}_p^{n+1}, q\right)
    \coloneqq 
    r_\text{f}(\ve{f}^{n+1},q) 
    + \sum_{i=1}^{J} \beta_i 
     r_\text{conv}(\ve{u}^{n+1-i},q) 
     \nonumber \\
    \phantom{\coloneqq}
    + r_\text{SIPG}({g}_p^{n+1},\ve{u}^{n+1-i}_{i=1,\dots,J_p},\ve{g}^{n+1},q)
    - \sum_{i=1}^{J} \frac{\alpha_i}{\Delta t} r_\text{Leray}(\ve{u}^{n+1-i},q).
    \label{eqn:rhs_ppe_discrete}
\end{gather}
Applying integration by parts to the forcing term, employing central
numerical fluxes,
and considering the boundary conditions from~\eqref{eq:ppe_BC_time_discretized}, 
we get the following form 
\begin{equation}
	r_\text{f}(\ve{f},q) 
    \coloneqq 
    (\ve{f}, \nabla q)_{\Omega_e} 
    - (\ve{f}\cdot\ve{n}, q)_{\partial\Omega_e\backslash\Gamma_h} 
    - \left(\ve{f}\cdot \ve{n} , q\right)_{\partial\Omega_e\cap\Gamma_N}.
\end{equation}
The convective term is written in a convective form. 
Following the same procedure, one obtains
\begin{equation}\label{eq:rhs_ppe_convective}
\begin{aligned}
		r_\text{conv}(\ve{u},q) \coloneqq 
        & -\left(\convectiveterm{ \ve{u}}{\ve{u}}, \nabla q\right)_{\Omega_e} 
        + \left(q, \avg{\convectiveterm{ \ve{u}} {\ve{u}}} \cdot\ve{n}\right)_{\partial\Omega_e\backslash\Gamma_h} 
        \\
		& 
        + \left(q, \convectiveterm{ \ve{u}}{\ve{u}}\cdot\ve{n}\right)_{\partial\Omega_e\cap\Gamma_N}.
\end{aligned}
\end{equation}
Applying integration by parts to the last term of~\eqref{eqn:rhs_ppe_discrete}, 
the Leray projection term can be rewritten as
\begin{equation}
\begin{aligned}
       r_\text{Leray}(\ve{u},q) 
       \coloneqq
       -\left(\nabla q, \ve{u} \right)_{\Omega_e} 
       + \left( q, \ve{u} \cdot \ve{n}\right)_{\partial\Omega_e\backslash\Gamma_h} 
       +  \left(q, \ve{u} \cdot \ve{n} \right)_{\partial\Omega_e\cap\Gamma_N}.
\end{aligned}	
\end{equation}
The term $r_\text{SIPG}({g}_p^{n+1},\ve{u}^{n+1-i},\ve{g}^{n+1},q)$ consists of all remaining boundary terms arising from the SIPG method and is given by
\begin{equation}
\begin{aligned}
		r_\text{SIPG}({g}_p^{n+1},\ve{u}^{n+1-i}_{i=1,\ldots,J_p},\ve{g}^{n+1},q) \coloneqq &  
        \left(q, 2 \tau g_p^{n+1} \right)_{\partial\Omega_e\cap\Gamma_N} 
        - \left(\nabla q,  g_p^{n+1} \ve{n}\right)_{\partial\Omega_e\cap\Gamma_N} 
        \\
        &- \left( q, \frac{\alpha_0}{\Delta t} \ve{g}^{n+1} \cdot  \ve{n} \right)_{\partial\Omega_e\cap\Gamma_D}
        \\
        & - \sum_{i=1}^{J_p} \hat{\beta_i}\left(q, \nu\nabla\times\left(\nabla\times\ve{u}^{n+1-i}\right))\cdot\ve{n}\right)_{\partial\Omega_e\cap\Gamma_D}.
\end{aligned}
\end{equation}

The last term in the above equation $\nabla\times\nabla\times\ve{u}^{n+1-i}$ is not straightforward to compute. It is not possible to reformulate the double curl term with first-order derivatives in the current setting, since first-order partial derivatives lack continuity. 
To overcome this burden, we apply a variant of the technique provided in \cite{Fehn2017, Krank2017} and
project $\nabla\times\ve{u}^{n+1-i}$ onto the auxiliary $L^2$-conforming space
{
    \edef\savedbaselineskip{\the\baselineskip}
    \footnotesize
    \setlength{\baselineskip}{\savedbaselineskip}
    \begin{equation*}
    \mathcal{V}_h^{\omega} = \biggl\{\, \ve{\omega}_h \in [L^2(\Omega_h)]^d :\,\ve{\omega}_h\bigl(\ve{x}(\ve{\xi})\bigr)\big|_{\Omega_e}= \widetilde{\ve{\omega}}_h^{\,e}(\ve{\xi})\big|_{\widetilde{\Omega}_e}\in V_{h,e}^\omega = \bigl[\mathbb{P}_{k_\omega}(\widetilde{\Omega}_e)\bigr]^d,\,e=1,\dots,N \,\biggr\}
    \end{equation*}
}%
with $k_\omega=k_p+1$. The result of the element-wise vorticity field $\ve{\omega}_h$ is then used to evaluate $\nabla\times\ve{\omega}_h$ at the quadrature points to approximate the boundary integrals.

\subsection{Momentum equation}
\label{sec:momentum_discretization}
Since the velocity space is non-conforming for the $H^1$ terms of the momentum equation, face integrals are necessary analogous to the $L_2$-conforming DG case. Therefore, the terms obtained after discretization are similar to those presented in \cite{still2026}. The fully discrete form is
\begin{equation}
    \label{eq:fully_discrete_momemtum_step}
    l_{u}\left(\ve{u}^{n+1}, \ve{u}^\star, \ve{v}\right)
    =
    r_u\left(\ve{u}^{n+1-i}_{i=1,\dots,J}, \ve{u}^\star, \hat{p}^{n+1}, \ve{f}^{n+1}, \ve{g}^{n+1}, \ve{h}^{n+1}, \ve{v}\right)
\end{equation}
for all $\ve{v}\in\mathcal{V}_h^u$, with the element contributions
summed over all $\Omega_e\in\Omega_h$.

The left-hand side,
\begin{equation*}
l_{u}\left(\ve{u}^{n+1}, \ve{u}^\star, \ve{v}\right)
        \coloneqq
        m(\ve{u}^{n+1}, \ve{v}) 
        + c(\ve{u}^{n+1}, \ve{u}^\star, \ve{v})
        + a(\ve{u}^{n+1}, \ve{v})
        ,
\end{equation*}
consists of the time derivative term $m(\ve{u},\ve{v})$, the convective term $c(\ve{u}, \ve{u}^\star, \ve{v})$, and the viscous contribution $a(\ve{u},\ve{v})$. 

\remark{
    In contrast to \cite{still2026}, we omit the normal-continuity and divergence penalty terms,
    since the Raviart--Thomas space chosen 
    naturally inherits the normal-continuity of the velocities enforced by the latter penalty term,
    and the divergence penalty term and Leray projection \emph{both} enforce incompressibility.
}

The time derivative term on the left hand side is given as
\begin{equation}
	m(\ve{u}, \ve{v}) 
    \coloneqq 
    \left(\frac{\alpha_0}{\Delta t}\ve{u}, \ve{v}\right)_{\Omega_e}.
\end{equation}
The convective term $c(\ve{u}, \ve{u}^\star, \ve{v})$ 
in the convective form using upwind fluxes is
\begin{equation}
	\begin{aligned}
		c(\ve{u}, \ve{u}^\star, \ve{v}) 
        \coloneqq& 
        \left(\ve{u}^{\star} \cdot \nabla \ve{u}, \ve{v}\right)_{\Omega_e} 
        - 
        \left(
            \left(\ve{u}^{\star}\cdot \ve{n}\right) \ve{u}, \ve{v}
        \right)_{\partial\Omega_e\backslash\Gamma_h} 
        \\
        &+ 
        \left(
            \left(
                \ve{u}^{\star}\cdot \ve{n}
            \right)
            \central{\ve{u}}
            +
            \nicefrac{1}{2}
            \abs{\ve{u}^{\star}\cdot \ve{n}}
            \jump{\ve{u}}, \ve{v}
        \right)_{\partial\Omega_e\backslash\Gamma_h} 
        \\	
		&+ 
        \left(
            \ve{v}, 
            \left(
                \abs{\ve{g}\cdot\ve{n}} - \ve{g}\cdot\ve{n}
            \right)\ve{u}
        \right)_{\partial\Omega_e\cap\Gamma_D}
        .
    \end{aligned}
\end{equation}
Similarly to the PPE, SIPG is employed for the viscous term to obtain
\begin{equation}
	\begin{aligned}
        a(\ve{u}, \ve{v}) 
        \coloneqq& 
        \left(
            \nu\nabla \ve{u}, \nabla \ve{v}
        \right)_{\Omega_e} 
        -
        \left(
            \nabla\ve{v}\cdot \ve{n}, \nu\ve{u}
        \right)_{\partial\Omega_e\cap\Gamma_D} 
        - 
        \left(
            \ve{v},\nu \nabla\ve{u}
            \cdot \ve{n} - 2 \nu \tau\ve{u}
        \right)_{\partial\Omega_e\cap\Gamma_D}
        \\
        &
        - 
        \left(
            \nabla \ve{v}\cdot\ve{n}, \nicefrac{1}{2} \, \, \nu\jump{\ve{u}}
        \right)_{\partial\Omega_e\backslash\Gamma_h}
        - 
        \left(
            \ve{v}, 
            \nu
            \left(
                \central{\nabla \ve{u}\cdot\ve{n}}-\tau\jump{\ve{u}}
            \right)
        \right)_{\partial\Omega_e\backslash\Gamma_h}.
    \end{aligned}
\end{equation}

The right-hand side $r_u$ of the momentum step~\eqref{eq:fully_discrete_momemtum_step} 
is the sum of the forcing term $f(\ve{f}^{n+1},\ve{v})$, 
the time-derivative term $m_r(\ve{u}^{n+1-i}_{i=1,\dots,J}, \ve{v})$, 
the pressure term $b_p(p,\ve{h}, \ve{v})$, 
the convective term $c_r(\ve{g},\ve{v})$ 
and the viscous term $a_r(\ve{g}, \ve{v})$ evaluated at appropriate times.
Here, the forcing and time derivative terms are defined as
\begin{equation}
	\begin{aligned}
	f(\ve{f}, \ve{v}) &\coloneqq (\ve{f}, \ve{v})_{\Omega_e} 
    \end{aligned}
\end{equation}
and 
\begin{equation}
	\begin{aligned}
        m_r(\ve{u}^{n+1-i}_{i=1,\dots,J}, \ve{v}) 
        \coloneqq &
        \left(
            \sum_{i=1}^{J}\frac{\alpha_i}{\Delta t}\ve{u}^{n+1-i}, \ve{v}
        \right)_{\Omega_e},
    \end{aligned}
\end{equation}
where the latter consists of the contributions from the previous time velocities originating from the BDF 
integrator. The remaining terms arising from the integration by parts of the convective operator are 
collected in 
\begin{equation}
	\begin{aligned}
        c_r(\ve{g}, \ve{v}) 
        \coloneqq 
        -
        \left(
            \ve{v}, \left(\ve{g}\cdot\ve{n}-\abs{\ve{g}\cdot\ve{n}}\right)\ve{g}
        \right)_{\partial\Omega_e\cap\Gamma_D}.
    \end{aligned}
\end{equation}
The byproduct of the SIPG discretization of the viscous term is
\begin{equation} \label{eq:viscous_sipg_rhs}
	\begin{aligned}
	a_r(\ve{g}, \ve{v}) 
    \coloneqq & 
    - 
    \left(
        \nabla \ve{v}\cdot \ve{n}, \nu \ve{g}
    \right)_{\partial\Omega_e\cap\Gamma_D} 
    + 
    \left(
        \ve{v}, 2\nu\tau\ve{g}
    \right)_{\partial\Omega_e\cap\Gamma_D}.
	\end{aligned}
\end{equation}

Note that the pressure term is treated differently compared to an $L^2$-conforming discretization. Since the space used for the velocity approximation ensures that $\nabla\cdot \ve{u}\in L^2(\Omega_h)$, integration by parts does not produce integrals on the interior faces, but only boundary integrals on $\partial\Omega_h$,
\begin{equation}
	\begin{aligned}
    	b_p(p, \ve{h}, \ve{v}) 
        \coloneqq& 
        \left( p, \nabla\cdot\ve{v}
        \right)_{\Omega_e} 
        - 
        \left(
            p \ve{n},\ve{v}
        \right)_{\partial\Omega_e\cap\Gamma_D}
        +
        \left(
            \ve{h},\ve{v}
        \right)_{\partial\Omega_e\cap\Gamma_N}
        ,
    \end{aligned}
\end{equation}
where the last term also includes the contribution of the boundary term from the viscous operator. This pressure term is simpler compared to the $L^2$-conforming discretization~\cite{still2026}.

\section{Numerical Results}
\label{sec:numerical_results}
Numerical experiments are conducted using a matrix-free implementation of the method based on the \texttt{deal.II} library~\cite{Arndt2026dealii9c8}.
Operators are applied in matrix-free fashion, using sum factorization on
tensor-product elements~\cite{KronbichlerKormann2012FEOperatorApplication,
KronbichlerKormann2019FastMatrixFreeDG, Vos2010FastHPfiniteElements}, with SIMD
vectorization over batches of
elements~\cite{KronbichlerKormann2012FEOperatorApplication}.
The momentum equation is solved using a GMRES solver, while for the PPE, the conjugate gradient method is employed.
The pressure Poisson step is preconditioned by a mixed-precision hybrid
multigrid method~\cite{KronbichlerWall2018performanceCGvsDGmatrixFree,
Fehn2020hybridMultigrid, Munch2023MatrixFreeMultigrid}.
In all the experiments presented below, solvers are run until the unpreconditioned residual has been reduced to either an absolute tolerance of $10^{-12}$ or a relative tolerance of $10^{-6}$, respectively. 

This section first demonstrates convergence rates in space and time numerically for smooth solutions in Sec.~\ref{sec:numerical_results_manufatured}. The mass conservation properties of the scheme are investigated in Sec.~\ref{sec:numerical_results_mass_conservation}, showing that the Leray projection acts like a penalty term enforcing a solenoidal velocity field.
Robustness under mesh deformation using higher-order finite element mappings is shown in Sec.~\ref{sec:numerical_results_robustness_under_deformation}.
In Sec.~\ref{sec:numerical_results_pressure_robustness}, we investigate the properties of the scheme with respect to pressure robustness, where decreasing the time step size reduces the impact of the continuous pressure on the velocity error.
We test the scheme in the transitional flow regime using the 3D Taylor--Green vortex problem and at the inviscid limit in Sec.~\ref{sec:numerical_results_vortex}, where we observe favorable numerical dissipation properties compared to an $L^2$-conforming dual splitting approach~\cite{Fehn2022a} using the same number of DoFs.
Finally, the Orr--Sommerfeld stability problem is solved in Sec.~\ref{sec:numerical_results_orrSommerfeld} to benchmark the behavior of the scheme within physically unstable problems.
The Orr--Sommerfeld problem still allows computing an analytical solution such that convergence rates can be computed in a setting more relevant to turbulent flows.

\subsection{Manufactured Solution}
\label{sec:numerical_results_manufatured}
To investigate the convergence of the method, we first consider the 2D Taylor--Green vortex problem in a square $\Omega=[-0.5, 0.5] ^2$ of length $1$. The solution of the incompressible Navier--Stokes equations with the right hand side $\ve{f}=\ve{0}$ is given as
\begin{equation}
    \begin{aligned}
        \ve{u}(\ve{x},t) &= \binom{-\sin(2\pi y)}{\phantom{+}\sin(2\pi x)} \exp(-4\nu \pi^2t )
        ,
        \\
        p(\ve{x},t) &= -\cos(2\pi x) \cos(2\pi y) \exp(-8\nu \pi^2t),
    \end{aligned}
\end{equation}
where $\nu=0.025$. The initial and boundary conditions are derived from the exact solution. The simulation is 
executed for the time interval $[0,1]$. The convergence rates are investigated in terms of the relative 
$L^2$ pressure and velocity errors,
\begin{equation}
    \epsilon_p = \left( \frac{||p-p_h||_{L^2(\Omega)}}{||p||_{L^2(\Omega)}} \right) \bigg\rvert_{t=T} \text{ and } \epsilon_u = \left( \frac{||\ve{u}-\ve{u}_h||_{L^2(\Omega)}}{||\ve{u}||_{L^2(\Omega)}} \right) \bigg\rvert_{t=T}
    .
\end{equation}

\subsubsection{Convergence in Space}
The spatial convergence test applies BDF-2 as a time integrator with $J_p=2$ and $\Delta 
t\approx6.1035\times10^{-5}$. 
Non-homogeneous Dirichlet boundary conditions are enforced on the domain's boundary.  The polynomial degree 
is chosen as $k_u=k_p=k$, with $k=1, \ldots, 5$. The spatial discretization is initially set to element lengths
$\Delta x=0.5$ and halved until the temporal discretization error dominates. Note here that without Leray 
projection, suboptimal convergence rates of both velocity and pressure are observed, which will be discussed later. Therefore, all 
numerical tests employ the Leray projection unless otherwise stated.

\begin{figure}[h!]
    \centering
   \begin{subfigure}{0.5\textwidth}
  \centering
  \includegraphics[width=1\linewidth]{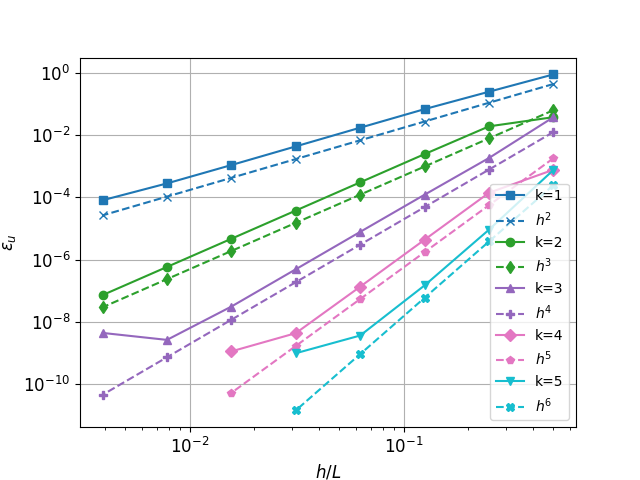}
  \caption{Convergence of the velocity}
\end{subfigure}%
\begin{subfigure}{.5\textwidth}
  \centering
  \includegraphics[width=1\linewidth]{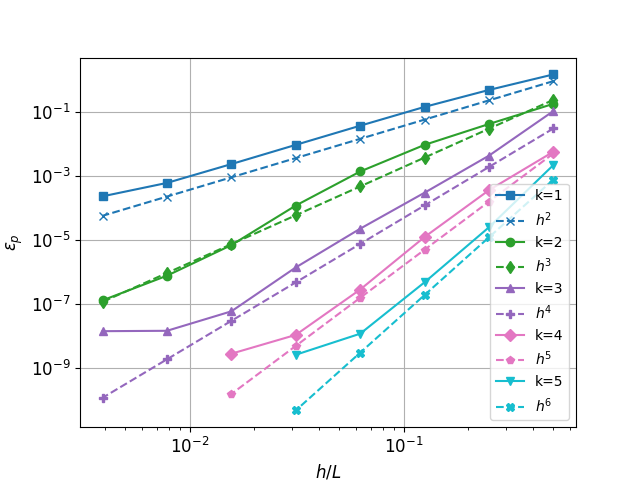}
  \caption{Convergence of the pressure}
\end{subfigure}
    \caption{Spatial convergence of velocity (left) and pressure (right) in the Taylor--Green vortex benchmark as obtained via the consistent splitting scheme for $k=1,\ldots,5$.
    }
    \label{fig:spatial_convergence}
\end{figure}

Fig.~\ref{fig:spatial_convergence} depicts the errors under spatial refinement. The observed convergence 
rates are in good agreement with the expectation of $\mathcal{O}(h^{k+1})$ for all polynomial degrees $k$ until the temporal discretization error is reached.

\remark{Similar errors and convergence rates are observed when Neumann boundary conditions are imposed on the velocity along the boundary of the domain.}

\begin{figure}[h!]
    \centering
   \begin{subfigure}{0.5\textwidth}
  \centering
  \includegraphics[width=1\linewidth]{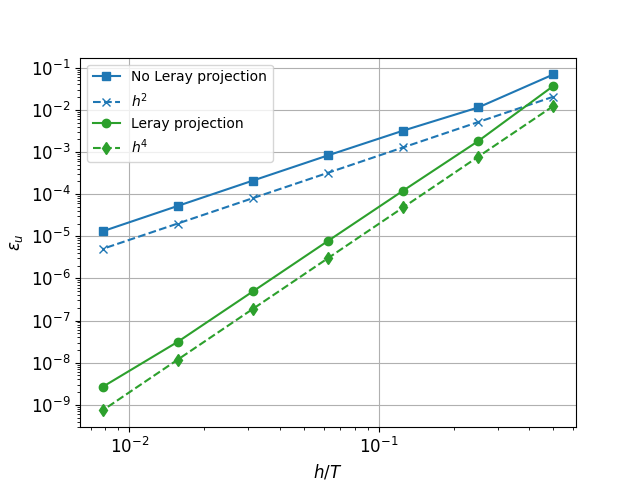}
  \caption{Convergence of the velocity}
\end{subfigure}%
\begin{subfigure}{.5\textwidth}
  \centering
  \includegraphics[width=1\linewidth]{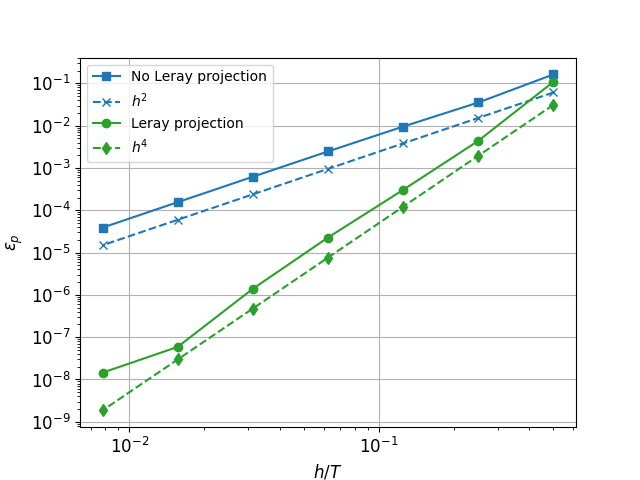}
  \caption{Convergence of the pressure}
\end{subfigure}
    \caption{Comparison of spatial convergence rates of velocity (left) and pressure (right) in the Taylor--Green vortex benchmark, with and without Leray projection, using degree $k=3$.
    }
    \label{fig:LerayNoLerayComparison}
\end{figure}

As mentioned above, Leray projection plays a crucial role in attaining appropriate convergence rates for both variables. To support our statement, we compare the convergence orders for the pressure and velocity variables with and without Leray projection on the case $k=3$. Fig.~\ref{fig:LerayNoLerayComparison} illustrates that without projection, the convergence orders for both variables are reduced to  $\mathcal{O}(h^{k-1})$, which is 2 orders lower than the optimal order of $\mathcal{O}(h^{k+1})$.

\subsubsection{Convergence in Time}
\begin{figure}[h!]
    \centering
   \begin{subfigure}{0.5\textwidth}
  \centering
  \includegraphics[width=1\linewidth]{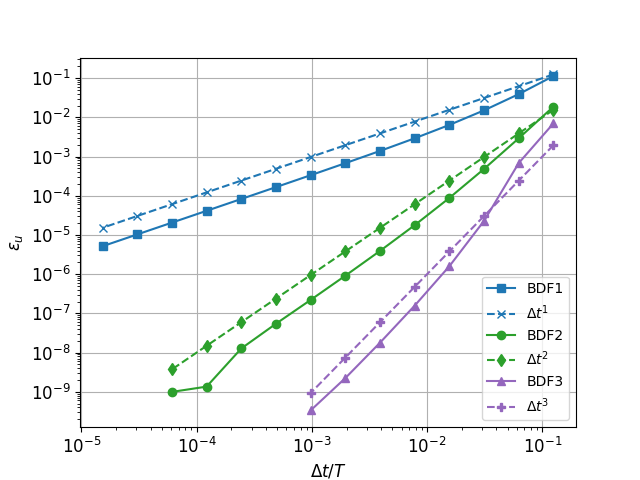}
  \caption{Convergence of the velocity}
\end{subfigure}%
\begin{subfigure}{.5\textwidth}
  \centering
  \includegraphics[width=1\linewidth]{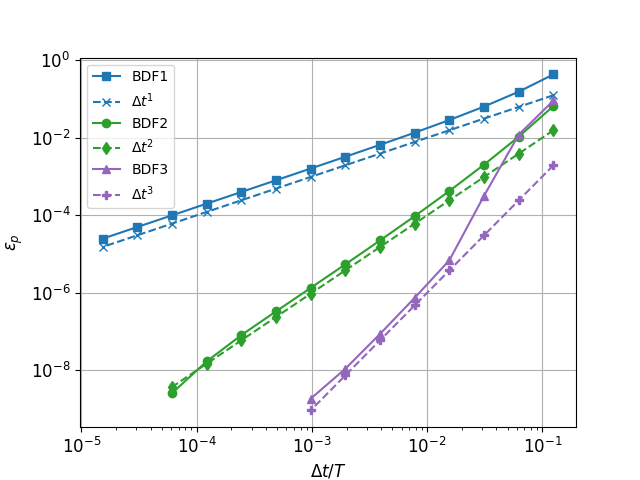}
  \caption{Convergence of the pressure}
\end{subfigure}
    \caption{Temporal convergence of velocity (left) and pressure (right) in the Taylor--Green vortex benchmark as obtained via the consistent splitting scheme for BDF-1 to BDF-3.}
    \label{fig:temporal_convergence}
\end{figure}

The convergence in time is investigated by adopting BDF time integrators of different orders and varying the 
time step size for each integrator. Similarly to \citet{still2026}, extrapolation orders are chosen as $J_p=J$ for BDF-1 
and BDF-2, while for BDF-3 $J_p=J-1$ is required to yield stable results in the numerical experiments 
conducted. To keep spatial errors low, fifth-order elements are employed and the 2D square domain is uniformly
refined by 5 recursive bisection steps, resulting in $\Delta x= 1/32$. As can be seen from Fig.~\ref{fig:temporal_convergence}, the 
results are in agreement with the theoretical convergence rates
$\mathcal{O}(\Delta t^{J})$ \cite{Liu2010} for all provided BDF time integrators.

\subsubsection{Mass Conservation Properties}
\label{sec:numerical_results_mass_conservation}
In this section we investigate the influence of the splitting and Leray projection on the 
divergence of the velocity field. Again, the 2D Taylor--Green vortex problem with identical parameters is considered.  A discretization with an element edge length of $\Delta x = 0.125$ and a time step size of $\Delta t = 3.9\times10^{-3}$ is chosen.

\begin{figure}[h!]
    \centering
   \begin{subfigure}{0.5\textwidth}
  \centering
  \includegraphics[width=1\linewidth]{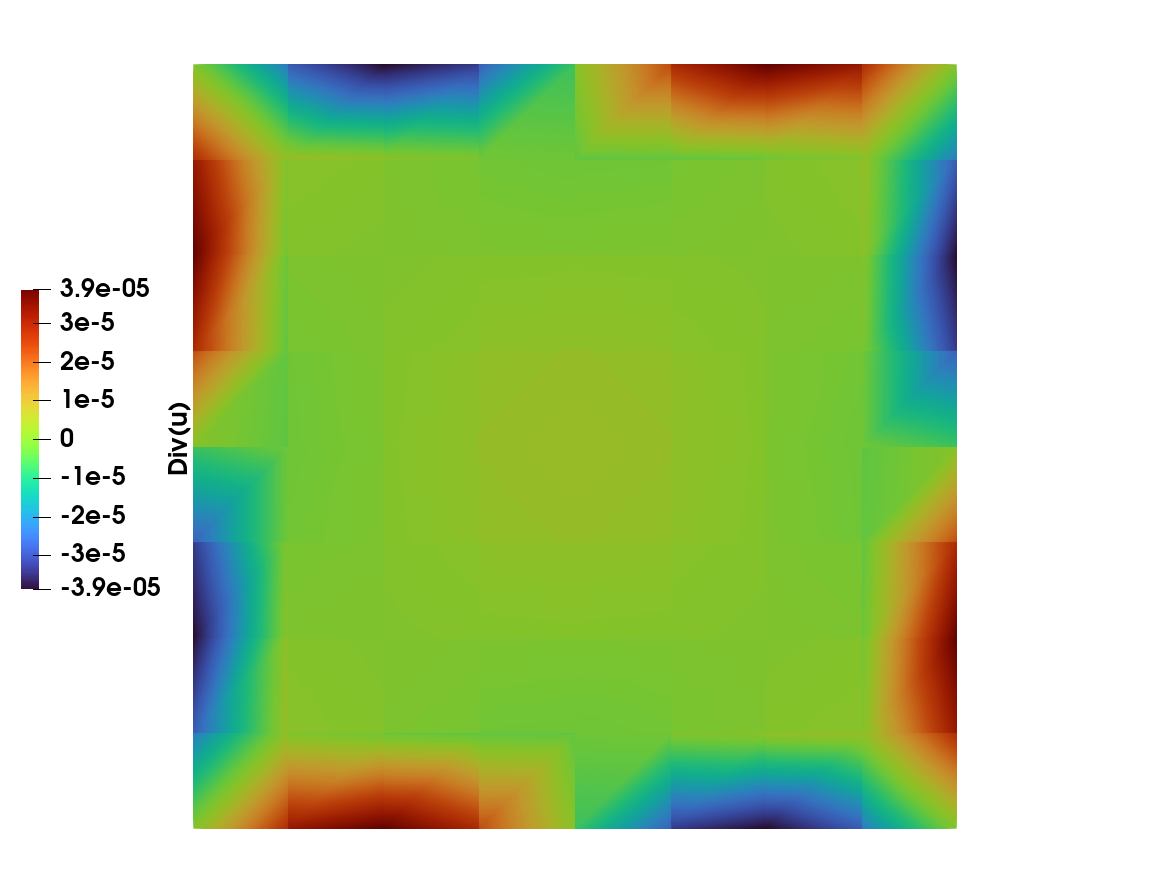}
  \caption{Distribution of $\nabla\cdot u$ at $t=T$  for $\Delta t=3.9\times10^{-3}$\\ with Leray projection}
\end{subfigure}%
\begin{subfigure}{0.5\textwidth}
  \centering
  \includegraphics[width=1\linewidth]{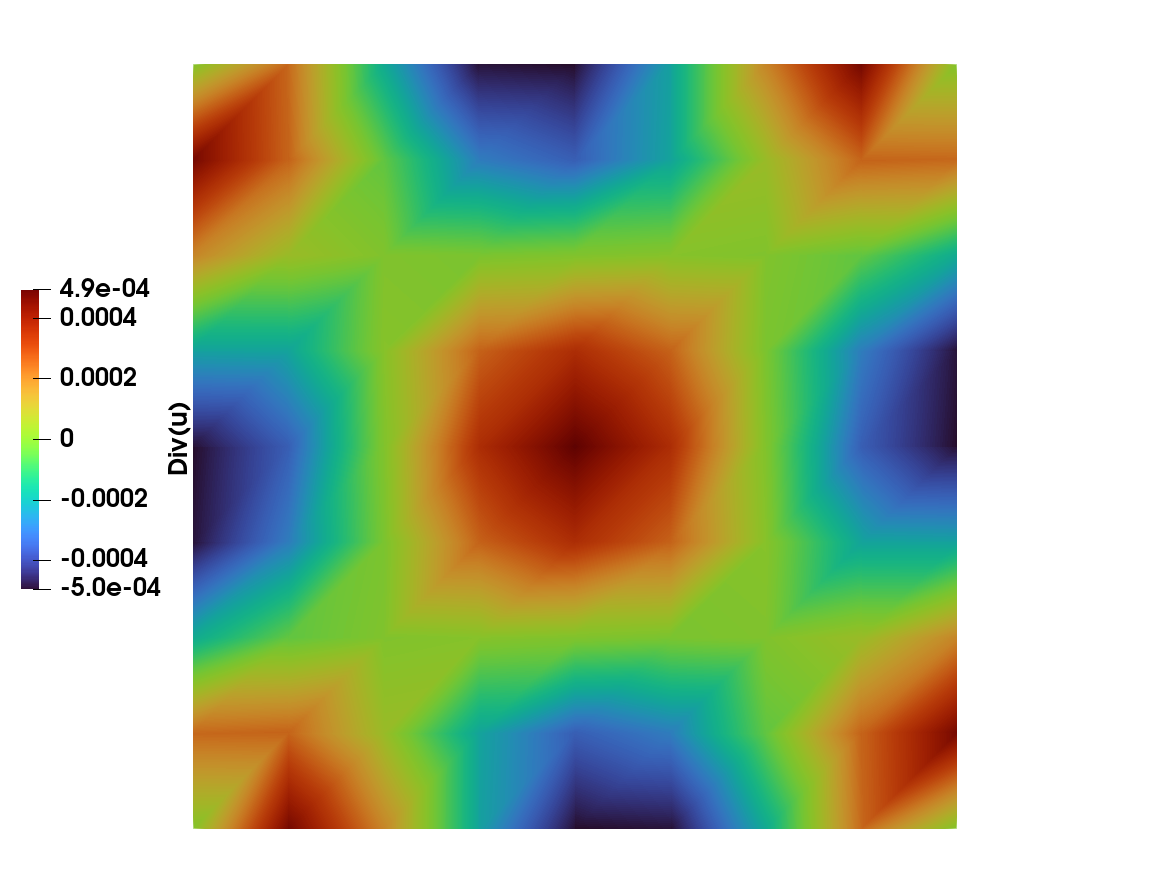}
  \caption{Distribution of $\nabla\cdot u$ at $t=T$  for $\Delta t=3.9\times10^{-3}$\\ without Leray projection}
\end{subfigure}
    \caption{Influence of Leray projection on the divergence field. Note the different scales in the two figures.}
    \label{fig:divComparisonLeray}
\end{figure}

As mentioned above, employing Leray projection is 
essential to obtain the theoretically expected convergence rates. To see the influence of the projection on the divergence, we compare the distribution of $\nabla\cdot\ve{u}_h$ 
across the whole domain for the two cases. The results presented in Fig.~\ref{fig:divComparisonLeray} reveal 
that the divergence is reduced by one order of magnitude by the Leray projection. However, it is also evident 
that the divergence error in the domain interior is significantly lower than near the 
domain's boundary. The reasons for this peculiarity can be found in the boundary conditions of the Leray 
projection as given in~\eqref{eq:leray_projection}. These boundary conditions introduce an error in the tangential component 
of the velocities from the old time steps, see \cite{Liu2009, Pacheco2021_c, still2026}.

Fig.~\ref{fig:divComparisonLeray} illustrates a crucial property of the consistent splitting scheme, namely that it enforces incompressibility only up to a discretization error, losing the pointwise $\nabla\cdot\ve{u}_h=0$ property inherent to the saddle-point system \cite{Cockburn2007, Demir2024}.
Therefore, in the next experiment, we examine 
the temporal discretization error on the divergence error of the splitting. The problem 
setup remains identical with the time step size varied between $2^{-3}$ and $2^{-16}$, and we additionally consider two more spatial resolutions with $\Delta x=0.5, 0.25$. The $L^2$ error 
in the divergence is computed as
\begin{equation*}
    \epsilon_{div}=\left(||\nabla\cdot\ve{u}_h||_{L^2(\Omega)}\right)\big\rvert_{t=T}
    \,. 
\end{equation*}

\begin{figure}[h!]
    \centering
   \begin{subfigure}{0.5\textwidth}
  \centering
  \includegraphics[width=1\linewidth]{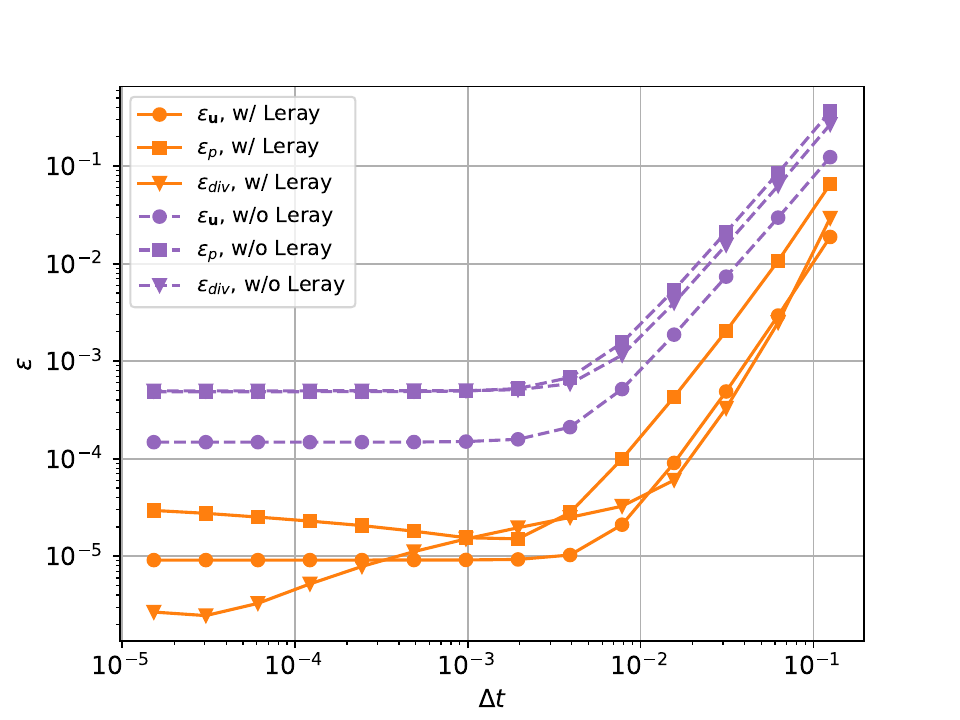}
  \caption{Convergence of the velocity $\ve{u}$, pressure $p$ and $\nabla\cdot u$ in time with and without Leray projection for $\Delta x=0.25$}
\end{subfigure}%
\begin{subfigure}{.5\textwidth}
  \centering
  \includegraphics[width=1\linewidth]{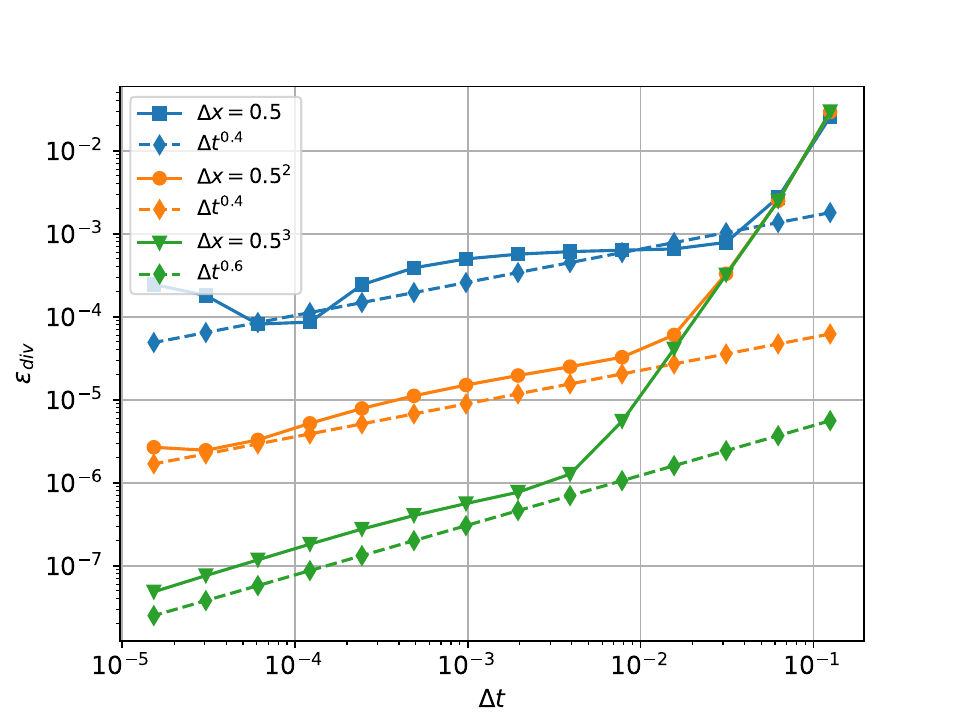}
  \caption{Convergence of $\nabla\cdot u$ in time for different spatial resolutions.}
\end{subfigure}
    \caption{Influence of time step size reduction on the velocity divergence for various spatial resolutions with and without Leray projection}
    \label{fig:divConvergence}
\end{figure}%
Fig. \ref{fig:divConvergence} presents the spatial errors of the 
velocity, pressure, and divergence fields under time step refinement with and without Leray projection, and for different spatial resolutions. From the previous experiment and \cite{Liu2009, Liu2010, LiuLiuPego2007}, the expectation of having lower error in the divergence with the Leray projection is also depicted in the left panel of the figure.  
We further observe that, without Leray projection, $\epsilon_{\mathrm{div}}$ saturates together with $\epsilon_u$ and $\epsilon_p$ at the same time step size. The saturation point is dictated by the spatial resolution. Conversely, it continues to decrease beyond that point with the projection, whereas pressure and velocity errors level off. However, the convergence rate is significantly reduced. The decrease with this reduced convergence rate continues until a second plateau is reached, again depending on the spatial resolution. This behavior indicates dependence of the divergence error on the time step size, such that mass conservation can be further improved with smaller time steps.

The general trend of the divergence converging slowly to zero as the discretization parameter decreases, while the pressure and velocity errors exhibit the expected convergence rates, is consistent with the observations of \citet{Shen2007}.

Even beyond the point where spatiotemporal discretization errors dominate, divergence errors can be reduced similarly to a penalty approach with penalty parameter $\mathcal{O}(\nicefrac{1}{\Delta t})$.

This effect is rooted in the momentum equation, specifically the impact of the Leray variable.
Taking the divergence of~\eqref{eq:momentum_equation_time_discretized} and substituting the pressure variable with the right-hand side of~\eqref{eq:ppe_time_discretized_leray}, one obtains
\begin{align}
        \nabla \cdot \ve{u}^{n+1} =& \frac{\Delta t}{\alpha_0} \nu \nabla^2 \left( \nabla \cdot \ve{u}^{n+1} \right) \\
        \nonumber 
        +& \frac{\Delta t}{\alpha_0} \nabla \cdot \left( -\ve{u}^{\star} \cdot \nabla \ve{u}^{n+1} + \ve{f}^{n+1} + \sum_{i=1}^{J} \beta_i (\ve{u}^{n+1-i} \cdot \nabla \ve{u}^{n+1-i} ) - \ve{f}^{n+1} \right) \\
         \nonumber 
        =& \frac{\Delta t}{\alpha_0} \nu \nabla^2 \left( \nabla \cdot \ve{u}^{n+1} \right) + \frac{\Delta t}{\alpha_0} \epsilon_{\text{extrapolation}}.
\end{align}
Thus, letting $\Delta t$ go to zero reduces the divergence error of the velocity. Here, the last term is the error introduced by the extrapolation of the convective term, which likewise vanishes for $\Delta t \to 0$. Simultaneously, the definition of the modified pressure increases the weighting of the Leray variable for smaller time step sizes.
For comparison, evaluating the same expression without the Leray correction terms leads to
\begin{align}
     \nabla \cdot \ve{u}^{n+1} =& \sum_{i=1}^J \frac{\alpha_i}{\alpha_0} \nabla \cdot \ve{u}^{n+1-i} + \frac{\Delta t}{\alpha_0} \nu \nabla^2 \left( \nabla \cdot \ve{u}^{n+1} \right) \\
     \nonumber 
     &+ \frac{\Delta t}{\alpha_0} \nabla \cdot \left( -\ve{u}^{\star} \cdot \nabla \ve{u}^{n+1} + \ve{f}^{n+1} + \sum_{i=1}^{J} \beta_i (\ve{u}^{n+1-i} \cdot \nabla \ve{u}^{n+1-i}) - \ve{f}^{n+1} \right) \\
     \nonumber
      =& \sum_{i=1}^J \frac{\alpha_i}{\alpha_0} \nabla \cdot \ve{u}^{n+1-i} + \frac{\Delta t}{\alpha_0} \nu \nabla^2 \left( \nabla \cdot \ve{u}^{n+1} \right) + \frac{\Delta t}{\alpha_0} \epsilon_{\text{extrapolation}}
      .
\end{align}
The first term on the right-hand side accumulates the errors from the previous time steps. Letting the time step size tend to zero leads to a divergence error independent of the time step size (assuming that the spatial error dominates). Choosing a smaller time step decreases the additional error added in each time step, but the total number of time steps increases, accumulating to the same error. 

\subsubsection{Robustness under Deformation}
\label{sec:numerical_results_robustness_under_deformation}
\begin{figure}[h!]
   \begin{subfigure}[t]{.5\textwidth}
      \centering
      \includegraphics[width=1\linewidth]{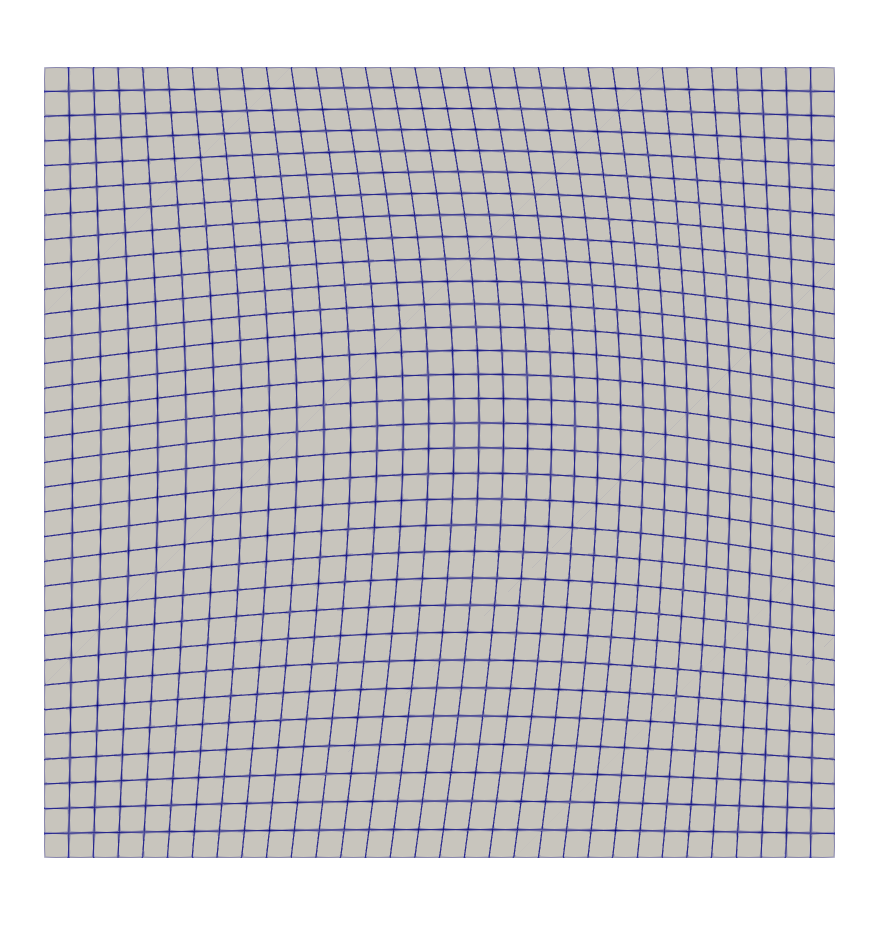}
      \caption{Deformation coefficient $\alpha=0.05$}
    \end{subfigure}
    \hfill
    \begin{subfigure}[t]{.5\textwidth}
      \centering
      \includegraphics[width=1\linewidth]{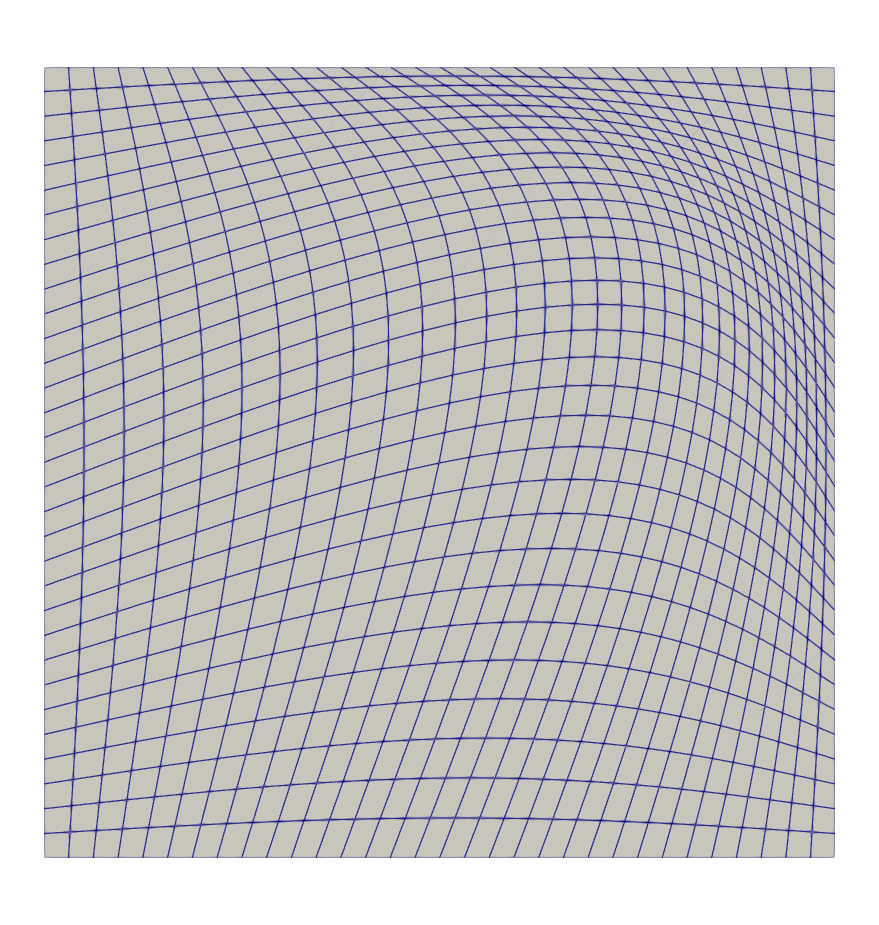}
      \caption{Deformation coefficient $\alpha=0.2$}
    \end{subfigure}
    \caption{Deformed mesh with
    different deformation coefficients $\alpha$.}
    \label{fig:deformed_grid_pressure}
\end{figure}

To showcase the behavior of the presented method with respect to grid deformation, 
the numerical experiments presented in this section consider increasing levels of grid anisotropy
by smoothly distorting the computational domain with increasing strength.
Each point in the square domain $\Omega = [-0.5, 0.5]^2$ is mapped, $(x,y) \mapsto (x+ s, y+s)$, where
the component-wise scalar displacement is given by
\begin{equation*}
    s(x,y)
    =
    \alpha\sin\left(
    \pi(x+1/2)\right)
    \sin\left(
    \pi(y+1/2)\right)
    ,
\end{equation*}
which is applied to both coordinates of each vertex of the grid. 
The coefficient $\alpha$ defines the strength of the deformation. 
Two examples of deformed grids, with $\alpha=0.05$ and $0.2$, 
are depicted in Fig.~\ref{fig:deformed_grid_pressure}. 
The latter corresponds to the largest deformation of the grid for
which we were able to execute the experiment.

Here, third-order curvilinear elements with spatial resolution $\Delta x=1/32\approx3.125\times10^{-2}$
and time step $\Delta t = 1/2^{14}\approx 6.1035\times10^{-5}$ are employed. 
Similarly to the previous experiments, Dirichlet boundary conditions are applied at the boundary. 
The coefficient $\alpha$ is chosen between $0.01$ and $0.2$, and the relative errors for the obtained 
velocity and pressure fields are calculated for different degrees of deformation. 
To further characterize the deformation, the maximum absolute eigenvalue $\lambda_{\max}$ 
of the Green--Lagrange strain tensor,
\begin{equation*}
    E=\frac{1}{2}\left(F^TF-I\right)
    ,
    \qquad
\end{equation*}
over the entire domain, with $F$ being the Jacobian of the displacement,
is reported alongside $\alpha$. 
The results in Tab.~\ref{tab:deformaiton} show only a moderate increase in the relative errors of the velocity and pressure fields as the deformation of the mesh increases, 
demonstrating that the method is robust with respect to mesh deformation.

\begin{table}
\begin{center}
    \begin{tabular}{|c|c|c|c|}
    \hline
     $\alpha$ & $\lambda_{\max}$ & $\epsilon_p$ & $\epsilon_u$ \\
     \hline
     0.01 & 0.039 & $1.60\times10^{-6}$ & $4.95\times10^{-7}$\\
     0.02 & 0.079 & $1.69\times10^{-6}$ & $5.11\times10^{-7}$\\
     0.05 & 0.211 & $2.36\times10^{-6}$ & $6.15\times10^{-7}$\\
     0.10 & 0.466 & $4.98\times10^{-6}$ & $9.29\times10^{-7}$\\
     0.15 & 0.766 & $9.78\times10^{-6}$ & $1.38\times10^{-6}$\\
     0.20 & 1.112 & $1.70\times10^{-5}$ & $1.98\times10^{-6}$\\
     \hline
    \end{tabular}
    \end{center}
    \caption{Relative errors of the pressure and velocity with respect to 
    the different deformation levels of the mesh}
     \label{tab:deformaiton}
\end{table}

\FloatBarrier

\subsection{Pressure Robustness}
\label{sec:numerical_results_pressure_robustness}
In this section, we investigate the pressure robustness property of our method and compare it to a coupled timestepping approach. In this regard, we consider a square domain $\Omega=[-1,1]^2$ with velocity and pressure quantities given as
\begin{equation}
    \begin{aligned}
        \ve{u}(\ve{x},t) 
        &=
        \binom{
            -\left(y^2/2-y^4/4\right)
            }{
            \phantom{+}\left(x^2/2-x^4/4\right)
            }
            \exp(t)
        ,
        \\
        p(\ve{x},t) &= \beta\left(x^4+y^4-\nicefrac{2}{5}\right)\exp(t ).
    \end{aligned}
\end{equation}
The right-hand side $\ve{f}$ in~\eqref{eq:NavierStokes} is computed to fulfill the Navier--Stokes equations, yielding
\begin{equation}
        \ve{f}(\ve{x},t) =
        e^t
        \binom{
        \displaystyle
        -y^2/2+y^4/4
        +e^t\left(x^2/2-x^4/4\right)(-y+y^3)
        +\nu(1-3y^2)+4\beta\,x^3
        }{
        \displaystyle
        x^2/2-x^4/4
        +e^t\left(y^2/2-y^4/4\right)(-x+x^3)
        -\nu(1-3x^2)+4\beta\,y^3,
        }
\end{equation}
where $\nu=1$ is used for our experiments. The simulations are executed for the time interval $[0,1]$ with $k_u=k_p=2$ and $\Delta x=0.125$. Periodic boundary conditions are applied at the domain boundary. Pressure robustness can be examined by varying the parameter $\beta$ between $10^0$ and $10^6$ for $\Delta t=2^{-11}$. Additionally, we conduct the same experiment for the consistent splitting method with $\Delta t =2^{-15}$ to show the influence of the time step size. 

\begin{figure}[h!]
    \centering
   \begin{subfigure}{0.5\textwidth}
  \centering
  \includegraphics[width=1\linewidth]{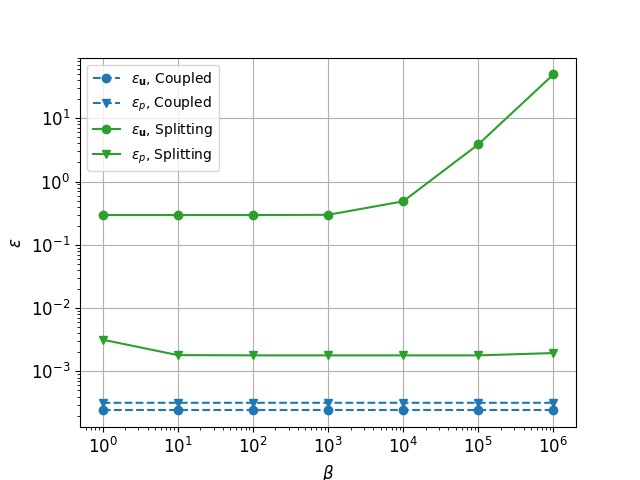}
  \caption{Errors obtained using the coupled solution approach or the consistent splitting scheme}
\end{subfigure}%
\begin{subfigure}{.5\textwidth}
  \centering
  \includegraphics[width=1\linewidth]{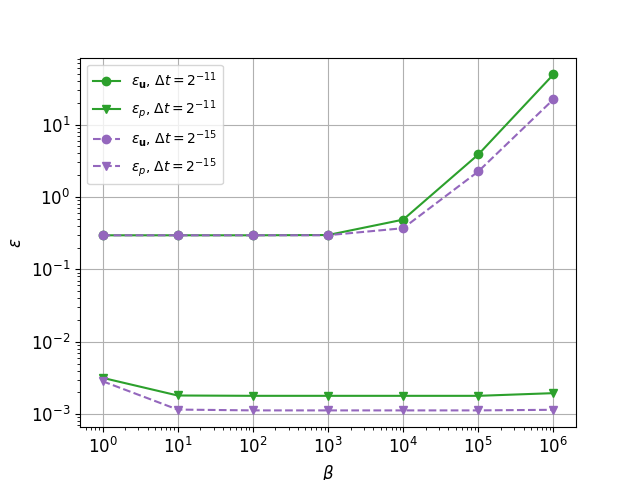}
  \caption{Errors obtained using the consistent splitting scheme with two different time step sizes $\Delta t=2^{-11}$ and $\Delta t = 2^{-15}$.
  }
\end{subfigure}
    \caption{Pressure robustness test for the coupled solution approach and consistent splitting scheme varying the parameter $\beta$.}
    \label{fig:pressure_robustness}
\end{figure}
The results in the left panel of Fig. \ref{fig:pressure_robustness} reveal that the velocity error is constant for all $\beta$ using the coupled approach with an $H(\operatorname{div})$-conforming discretization~\cite{Schroeder2017, Han2022}. Using the consistent splitting method, the velocity error remains constant only up to a certain point: As soon as $\beta$ reaches the value of $10^4$, the velocity error starts to increase, which is caused by the larger divergence error. 
The current formulation of the incompressible Navier--Stokes equations cannot guarantee pointwise zero $\nabla\cdot \ve{u}$ even for the $H(\operatorname{div})$-conforming discretization with $\nabla\cdot\mathcal{V}_h^u\subset\mathcal{V}_h^p$, while it is a direct result of the continuity equation adopting a mixed formulation~\cite{Schroeder2017}.

The right panel of Fig.~\ref{fig:pressure_robustness} illustrates the influence of time step size on the pressure robustness property of the presented method. The deterioration of the velocity error with respect to the parameter $\beta$ depends on the size of the time step. It remains lower for smaller time step sizes, meaning that the method is closer to being pressure robust as the time step size decreases. These observations are consistent with the results presented in the mass conservation experiment, which can also be observed in Tab. \ref{tab:div_errors_couples_splitting}.
\begin{table}[ht]
\centering
\begin{tabular}{l|lll}
\hline
 & Coupled & \multicolumn{2}{c}{Consistent splitting} \\
$\beta$ & & $\Delta t = 2^{-11}$ & $\Delta t = 2^{-15}$ \\
\hline
$1$    & $3.807\times10^{-13}$ & $3.323\times10^{-3}$ & $2.016\times10^{-3}$ \\
$10^2$ & $2.695\times10^{-14}$ & $3.323\times10^{-1}$ & $2.016\times10^{-1}$ \\
$10^4$ & $3.982\times10^{-14}$ & $3.322\times10^{1}$  & $2.016\times10^{1}$ \\
$10^6$ & $3.055\times10^{-14}$ & $3.363\times10^{3}$  & $2.009\times10^{3}$ \\ 
\hline
\end{tabular}
\caption{$L^2$ errors of $\operatorname{div}(\ve{u}_h)$ for the coupled and consistent splitting approaches.}
\label{tab:div_errors_couples_splitting}
\end{table}%
As expected, for the coupled approach, the divergence error is essentially independent of the parameter $\beta$  and remains zero up to computational round-off errors. However, for the splitting method, the error scales with  the magnitude of parameter $\beta$ and thus affects the behavior of the velocity error. Additionally, decreasing the time-step size reduces the divergence error for the present method, as previously observed,  and is in agreement with Fig. \ref{fig:pressure_robustness}.

\subsection{3D Taylor--Green Vortex}
\label{sec:numerical_results_vortex}
The properties of the consistent splitting scheme are examined in a transitional flow setting adopting the widely used 3D Taylor--Green vortex \cite{TaylorGreen1937} benchmark, with the parameters given in \citet{Wang2013}. The computational domain is a cube, $\Omega = [-\pi, \pi]^3$,
with initial conditions given by
\begin{equation}
    \begin{aligned}
        \ve{u}(\ve{x},t=0) 
        &= 
        \begin{pmatrix}
        \sin(x) \cos(y) \cos(z) \\
        -\cos(x) \sin(y) \cos(z) \\
        0
        \end{pmatrix}
        ,
        \\
        p(\ve{x},t=0) &= \frac{1}{16}\left( \cos(2x_1)+\cos(2x_2)\right) \left( \cos(2x_3) + 2\right).
    \end{aligned}
\end{equation}
The time interval of interest ranges from $t=0$ to $T_f = 20$ with a time step 
$\Delta t \approx3.9\times10^{-3}$, which is slightly larger than the average time step employed 
in \citet{still2026} for the same experiment. 
The viscosity is set to $6.25\times10^{-4}$ to obtain $\mathrm{Re}=\nicefrac{1}{\nu} = 1600$. 
Periodic boundary conditions are applied on all boundaries. 
The following quantities of interest are reported: dissipation rate of the total kinetic energy 
$-\frac{\mathbf{d}E}{\mathrm{d}t}$, the molecular dissipation rate $\epsilon$,
\begin{equation*}
    E\coloneqq 
    \frac{
        \int_\Omega \nicefrac{1}{2}\,\, \ve{u} \cdot \ve{u} \,\mathrm{d}\ve{x}
    }{
        \int_\Omega 1 \,\mathrm{d}\ve{x}
    }
    \,,
    \quad
    \epsilon
    \coloneqq
    \frac{
        \nu \int_\Omega \nabla \ve{u} : \nabla \ve{u} \,\mathrm{d}\ve{x}
    }{
        \int_\Omega 1 \,\mathrm{d}\ve{x}
    }
    ,
\end{equation*}
and the numerical dissipation rate, $-\frac{\mathrm{d}E}{\mathrm{d}t}-\epsilon$.
To resolve the time derivative in this expression, a second-order central difference scheme is used wherever applicable, while the interval end points consider first-order forward/backward differences.

The results obtained are verified against the 
literature~\cite{Brachet1983, Gassner2013, Fehn2018b, still2026}, where the experimental setups and the 
numerical methods considered differ slightly from one reference to another.
\citet{Fehn2018b} used a very fine spatial resolution with a couple of billion DoFs 
within a DG formulation, 
while \citet{still2026} provided the DG discretization of the consistent 
splitting method with 21 million DoFs. Direct numerical simulation was proposed by~\citet{Brachet1983}, and \citet{Gassner2013} opted for implicit large-eddy simulation. 
To obtain a thorough comparison with \citet{still2026}, we set up two experiments varying $k_u$,
\begin{enumerate}
    \item[i)] $k_u=4$, giving the same number of DoFs for the pressure as in \cite{still2026}, 
but only 12 million DoFs for the velocity, and 
    \item[ii)] $k_u=5$, which results in equal number of DoFs for the velocity and almost double the amount of DoFs for the 
pressure compared to \citet{still2026}.
\end{enumerate}
\begin{figure}[h!]
    \begin{subfigure}[t]{.49\textwidth}
        \centering
        \includegraphics[width=\linewidth]{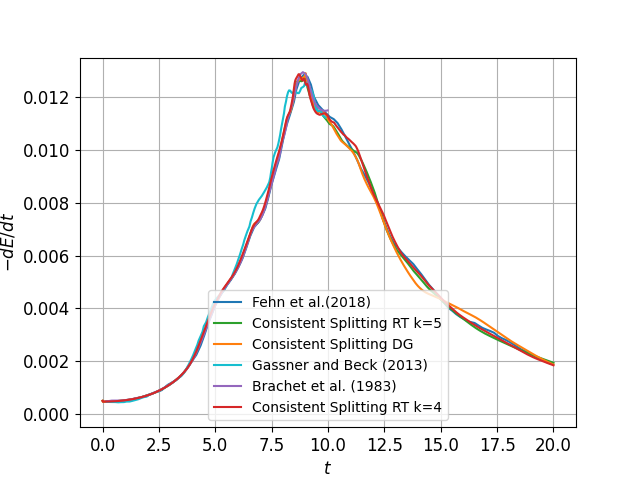}
        \caption{Kinetic energy dissipation}
    \end{subfigure}
    \hfill
    \begin{subfigure}[t]{.49\textwidth}
        \centering
        \includegraphics[width=\linewidth]{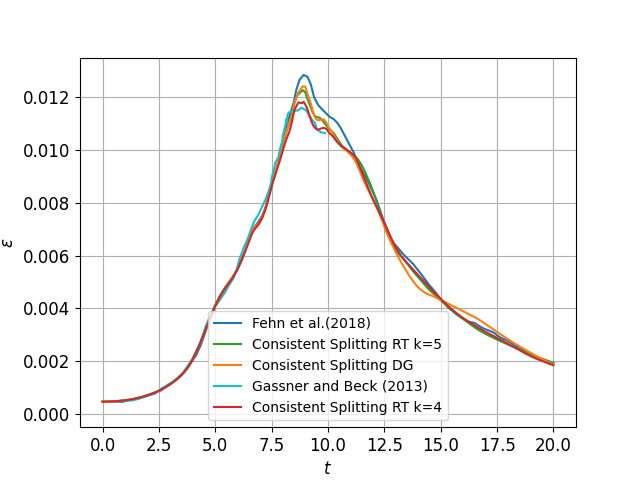}
        \caption{Molecular energy dissipation}
    \end{subfigure}
    \vspace{0.5cm}
    \centering
    \begin{subfigure}[t]{.49\textwidth}
        \centering
        \includegraphics[width=\linewidth]{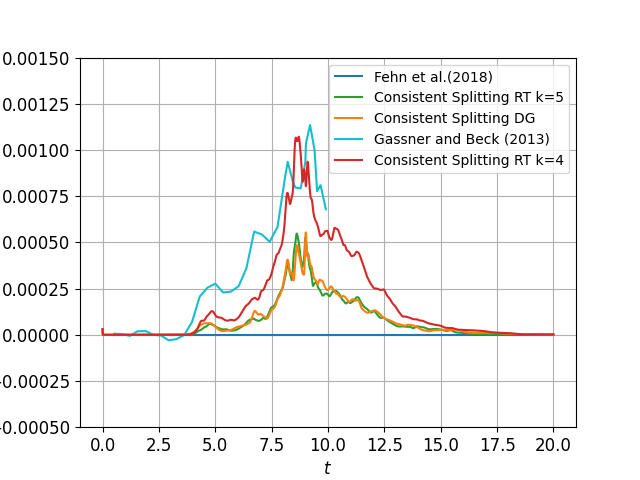}
        \caption{Numerical dissipation}
    \end{subfigure}
    \caption{Comparison of Kinetic and Molecular dissipation rates as well as numerical dissipation rate to reference values from \cite{Fehn2018b, Gassner2013, Brachet1983, still2026}. $\mathcal{RT}_4$ and  $\mathcal{RT}_5$ have effective resolutions of $160^3$ and $192^3$ spatial points, respectively.}
    \label{fig:taylor_green_k4-5}
\end{figure}
Fig.~\ref{fig:taylor_green_k4-5} compares the splitting scheme with reference values, showing excellent agreement. 
Minor differences are observed for the kinetic energy dissipation rate, and $\mathcal{RT}_4$ hits a lower peak than $\mathcal{RT}_5$ in the molecular energy dissipation.
Both consistent splitting $\mathcal{RT}$ discretizations yield results matching the highly resolved reference by \citet{Fehn2018b} better than the closely related $L^2$-conforming DG discretization for the decay phase.

We conduct an additional experiment comparing the coupled and consistent splitting approaches. We set $k_u = k_p = 7$,  the spatial resolution $\Delta x = 2\pi L/8$ and $\Delta t = 1.26\times10^{-2}$, while keeping all other parameters from the previous experiment unchanged. The simulation results from \cite{Fehn2018b} serve as a reference solution.
\begin{figure}[h!]
    \begin{subfigure}[t]{.49\textwidth}
        \centering
        \includegraphics[width=\linewidth]{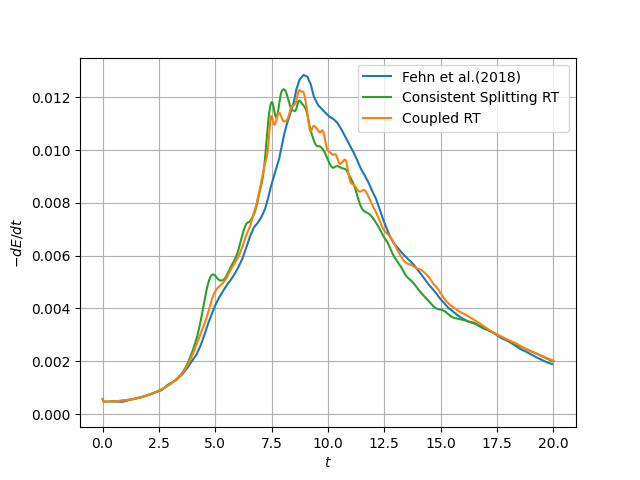}
        \caption{Kinetic energy dissipation}
    \end{subfigure}
    \hfill
    \begin{subfigure}[t]{.49\textwidth}
        \centering
        \includegraphics[width=\linewidth]{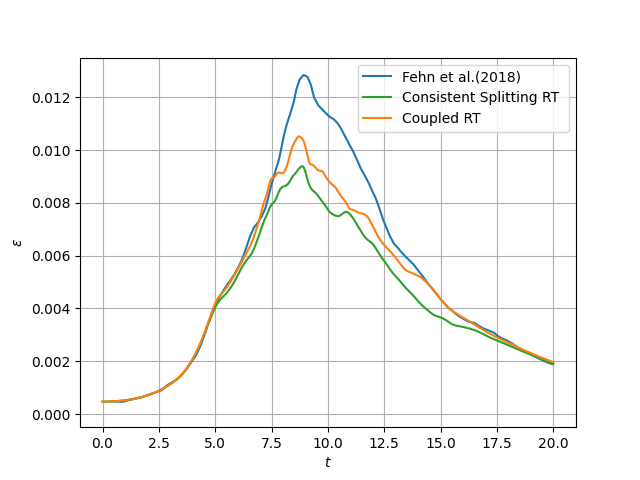}
        \caption{Molecular energy dissipation}
    \end{subfigure}
    \vspace{0.5cm}
    \centering
    \begin{subfigure}[t]{.49\textwidth}
        \centering
        \includegraphics[width=\linewidth]{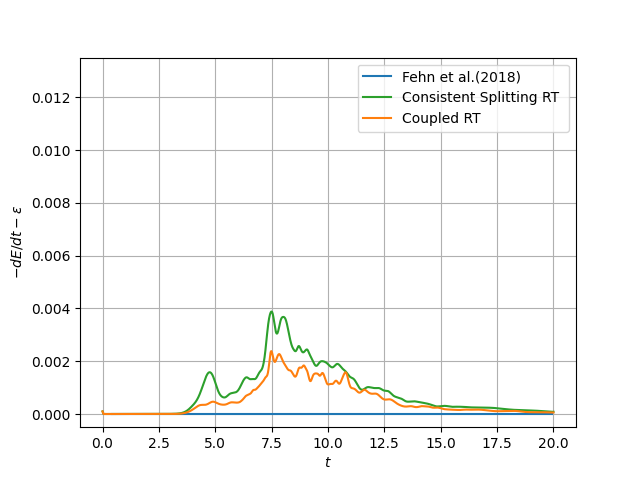}
        \caption{Numerical dissipation}
    \end{subfigure}
    \caption{Comparison of the splitting method and the coupled solution approach (both with an effective resolution of $64^3$ spatial points)   to the reference solution from \cite{Fehn2018b}}
    \label{fig:taylor_green_k7}
\end{figure}
All graphs in Fig.~\ref{fig:taylor_green_k7} illustrate that both approaches reproduce the physics of the problem. However, the coupled approach yields slightly better results than the consistent splitting scheme, which can be seen from the molecular dissipation rate and the numerical dissipation.

To examine the robustness in underresolved turbulence of our method, we perform a further investigation employing inviscid flow, meaning $Re=\infty$. For this purpose, we set $k_u=k_p=3$ while all other parameters of the experiment remain unchanged. We compare the total kinetic energy $E$, the maximum vorticity over the domain $\|\omega\|_\infty$, and enstrophy
$\mathcal{E}\coloneqq 
    \frac{
        \int_\Omega \nicefrac{1}{2}\,\, \ve{\omega} \cdot \ve{\omega} \,\mathrm{d}\ve{x}
    }{
        \int_\Omega 1 \,\mathrm{d}\ve{x}
    }$, 
together with the dissipation rate of the energy $-\frac{dE}{dt}$ to the results reported for an $L^2$-conforming DG method in \cite{Fehn2022a}. The solution at the finest level from \citet{Fehn2022a} serves as a reference, while we compare to a simulation from that work with identical resolution.

\begin{figure}[h!]
    \begin{subfigure}[t]{.49\textwidth}
        \centering
        \includegraphics[width=\linewidth]{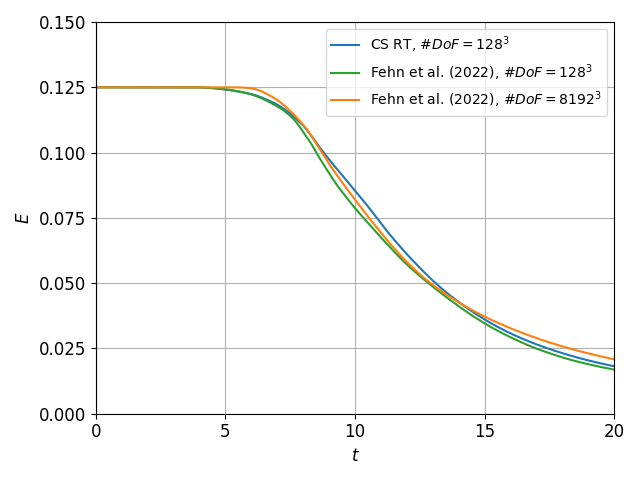}
        \caption{Kinetic energy}
    \end{subfigure}
    \hfill
    \begin{subfigure}[t]{.49\textwidth}
        \centering
        \includegraphics[width=\linewidth]{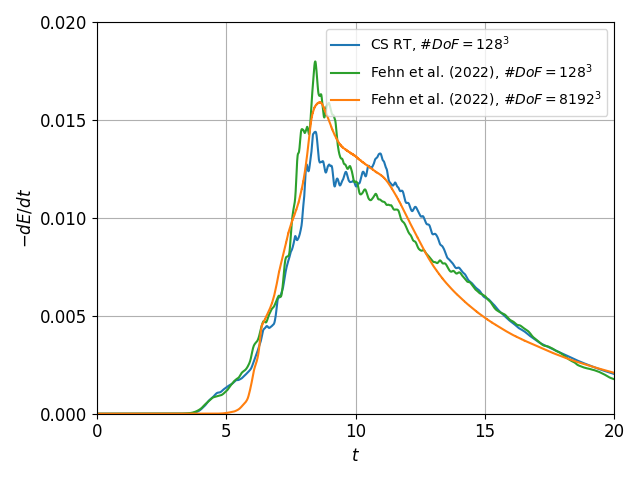}
        \caption{Kinetic energy dissipation}
    \end{subfigure}
    \vspace{0.5cm}
    \begin{subfigure}[t]{.49\textwidth}
        \centering
        \includegraphics[width=\linewidth]{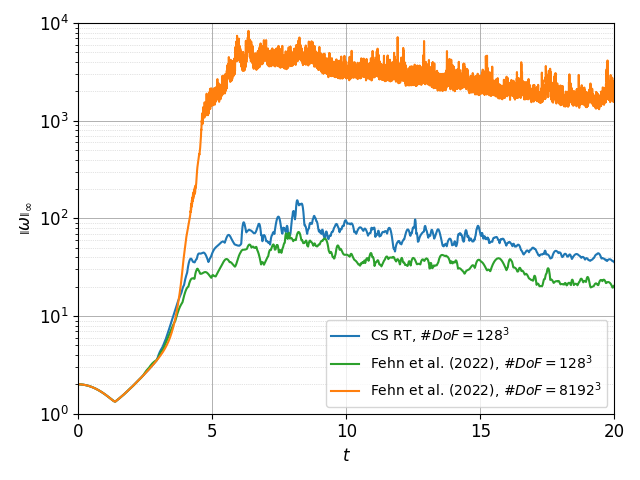}
        \caption{Maximum Vorticity}
    \end{subfigure}\begin{subfigure}[t]{.49\textwidth}
        \centering
        \includegraphics[width=\linewidth]{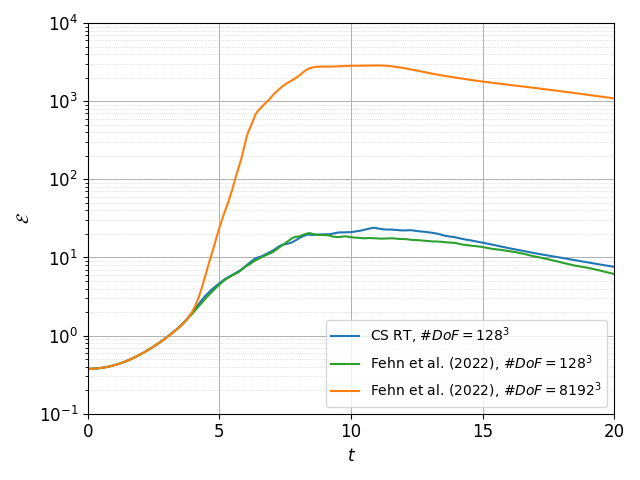}
        \caption{Enstrophy}
    \end{subfigure}
    \caption{
        Kinetic energy, kinetic energy dissipation, maximum vorticity and enstrophy over time as obtained with the consistent splitting scheme compared to reference values from \citet{Fehn2022a} using an $L^2$-conforming DG approach.
    }
    \label{fig:taylor_green_inviscid}
\end{figure}

To quantify the difference between the consistent splitting $\mathcal{RT}$ discretization and the
$L^2$-conforming approach, the relative $L^2$ error is computed over $t=[0,20]$.
Tab. \ref{tab:relative_l2_difference} lists the errors, taking the high resolution results from \citet{Fehn2022a} as reference. The kinetic energy, maximum vorticity and enstrophy provided by the present scheme are closer to the reference, while the kinetic energy dissipation rate shows slightly worse agreement. More importantly, the results demonstrate that the scheme remains fully robust, with non-negative numerical dissipation rates, which coincide with the kinetic energy dissipation in this inviscid example.

\begin{table}[ht]
\centering
\begin{tabular}{l|cccc}
\hline
 & Energy & Energy Dissipation & Maximum Vorticity & Enstrophy \\
\hline
Consistent Splitting  & 0.022 & 0.145 & 0.980 & 0.992 \\
Fehn et al. (2022) & 0.028 & 0.120 & 0.988 & 0.993 \\
\hline
\end{tabular}
\caption{Relative $L^2$ errors in QoIs of the present approach and an $L^2$-conforming DG method by \citet{Fehn2022a}, using the same number of DoFs. Highly resolved results taken from \citet{Fehn2022a} serve as the reference.}
\label{tab:relative_l2_difference}
\end{table}

\subsection{Orr--Sommerfeld Stability Problem}
\label{sec:numerical_results_orrSommerfeld}

To further investigate the accuracy, stability, and robustness of the solver for transitional flow, in this section, we focus on the Orr--Sommerfeld stability problem applied to 2D Poiseuille flow, which has also been employed, e.g., in~\cite{Shahbazi2007, Fehn2018b}. Linear stability theory~\cite{Fischer1997} provides an accurate reference solution, making this problem a suitable benchmark to assess the performance of the $H(\mathrm{div})$-conforming consistent splitting method. We consider a rectangular $2D$ channel $[0,L]\times[-H,H]$, 
prescribing periodic boundary conditions in the streamwise direction and no-slip boundary conditions at the 
upper and lower walls at $y=\pm H$. 
The mean flow in the channel is given by $\ve{U}=\left(U_1(y),0\right)$ with $U_1(y)/U_{max}=1-(y/H)^2$, i.e., Poiseuille flow. 
To maintain the mean flow, the constant external body force 
$\ve{f} =\left(\frac{2\nu U_{max}}{H^2},0\right)$ is applied. 
The initial velocity for the problem is given by the solution of the Orr--Sommerfeld equation, 
which is obtained according to the steps described in~\cite{Drazin_2004}:
i) introduce a disturbance to the mean flow that fulfills the incompressible Navier--Stokes equations, 
ii) linearize the Navier--Stokes equations and use the ansatz  
\begin{equation*}
    \begin{aligned}
        u_1(\ve{x}, t) &= U_1(y)+\epsilon Re\left\{\frac{d\psi}{dy}\exp(i(\alpha x -\omega t))\right\}
        ,
        \\
        u_2(\ve{x}, t) &=-\epsilon Re\left\{i\alpha\psi(y)\exp(i(\alpha x -\omega t))\right\}
        ,
    \end{aligned}
\end{equation*} 
leading to the Orr--Sommerfeld equation
\begin{equation}
    \label{eq:orr-sommerfeld}
    i\alpha\left[\left(U_1-\frac{\omega}{\alpha}\right)\left(\psi''-\alpha^2\psi\right)-U_1''\psi\right]=\nu\left(\psi''''-2\alpha^2\psi''+\alpha^4\psi\right)
    .
\end{equation}
Following \cite{Fehn2018b, Fischer1997}, the following boundary conditions and parameters are considered: 
$\psi(-H)=\psi(H)=0$, $\psi'(-H)=\psi'(H)=0$, $H=1$, $U_{max}=1$, $Re = 7500$, $\alpha=1$ and 
$\epsilon = 10^{-5}$. To solve the Orr--Sommerfeld equation, the spectral Galerkin method with only one 
finite element of degree $k=200$ is applied, resulting in the generalized eigenvalue problem 
$\mathbf{A\Psi}=\lambda\mathbf{B\Psi}$ for $\lambda =-\omega$ 
and $\mathbf{\Psi} = \left(\Psi_1, \ldots, \Psi_{k+1}\right)$. 
Solving this eigenvalue problem with complex frequency $\omega$ yields the single unstable solution of 
the Orr--Sommerfeld equation. The solution is then utilized in the above ansatz to initialize the simulation 
which is run until $T=2\,T_0$ with $T_0 = \alpha L/\omega_r$ being the traveling time of 
Tollmien--Schlichting waves through the domain. 
We employ a BDF-3 scheme for time integration with the time step $\Delta t$ chosen according to the CFL condition 
$\Delta t 
=
\frac{\operatorname{Cr}}{k_u^{1.5}}
\frac{h}{\|u\|_{max}}$ with $Cr=0.2$ and $\|u\|_{max}=U_{max}$.

\begin{figure}[h!]
   \begin{subfigure}[t]{.5\textwidth}
      \centering
      \includegraphics[width=1\linewidth]{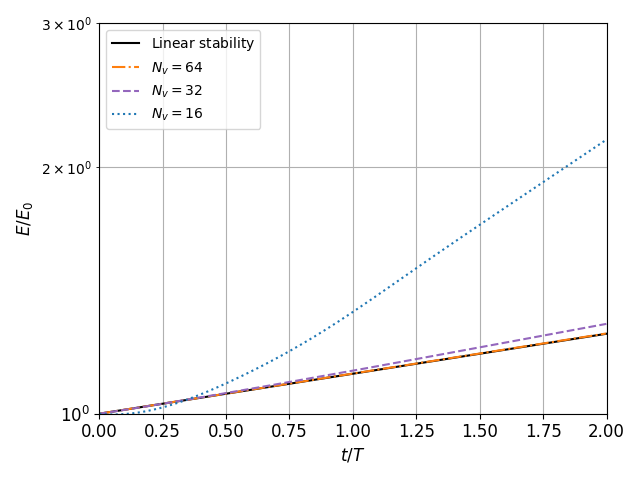}
      \caption{Perturbation Energy Evolution over Time for $k=2$ and different refinement levels}
    \end{subfigure}
    \hfill
    \begin{subfigure}[t]{.5\textwidth}
      \centering
      \includegraphics[width=1\linewidth]{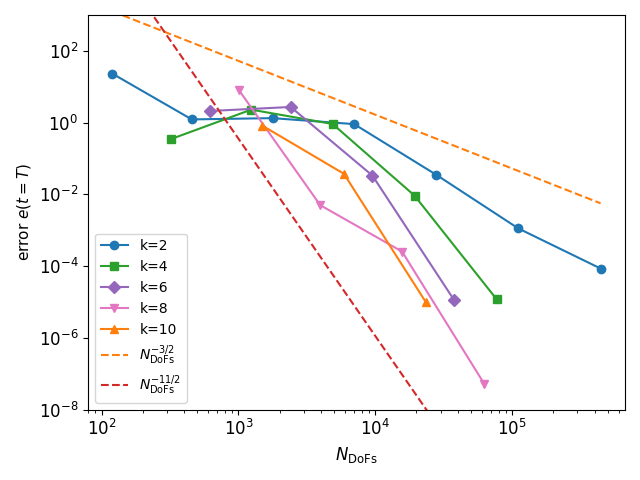}
      \caption{Convergence of Perturbation Energy for $k=2,4,\ldots,10$}
    \end{subfigure}
    \caption{Perturbation energy evolution and convergence for the Orr--Sommerfeld stability problem.}
    \label{fig:orr_sommerfeld_convergence}
\end{figure}

First, we consider the evolution of the perturbation energy, $E=
\int_\Omega\|\ve{u}-\ve{U}\|^2 d\ve{x}$, over time. According to linear stability theory, an exponential growth of the perturbation energy is expected, $E(t)/E(0)=\operatorname{exp}(2\omega t)$. To examine how well our method approximates the exact solution, we fix the polynomial degrees as $k_u=k_p = 2$ and vary the resolution of the mesh. As shown in the left panel of Fig.~\ref{fig:orr_sommerfeld_convergence}, with $N_v=32$ ($N_v$ corresponds to a number of elements in vertical direction and coincides with the number of elements in horizontal direction), the perturbation energy is in very good agreement with the theoretical expectation, while a mesh with $N_v=64$ leads to a solution indistinguishable from the theoretical one.

Varying the polynomial degrees $k_u=k_p=k$ between $2$ and $10$ and mesh resolution, we can further investigate convergence properties of the perturbed flow.
As can be seen from Fig.\ref{fig:orr_sommerfeld_convergence}, the error of the perturbation energy converges with expected rates (graph on the right), while with the same number of DoFs, higher-order elements provide lower errors per DoF compared to lower order elements.

\FloatBarrier

\section{Concluding Remarks}
\label{sec:conclusion}

This work establishes a consistent splitting formulation of the incompressible Navier--Stokes equations combined with $H(\mathrm{div})$-conforming velocity 
approximation. The consistent splitting 
scheme by \citet{Liu2009} considered here enforces incompressibility implicitly, as opposed to standard 
projection schemes through a projection of the velocity onto a divergence-free space.  
This work sheds light on the implications of such a choice, where Raviart–Thomas elements enforce normal 
continuity directly, obviating associated penalty terms used in comparable $L^2$-conforming 
approaches~\cite{still2026, Fehn2017, Schussnig2025b}. Together, consistent boundary conditions and linearly implicit 
convection yield a method requiring one pressure Poisson solve and one linearly implicit momentum solve per 
time step, without nonlinear iterations.

The numerical results demonstrate the expected higher-order convergence rates in space and temporal 
accuracy up to third order using BDF time integrators. Numerical benchmarking of the method confirmed 
that
\begin{enumerate}
\item[i)] moderate mesh deformation barely impacts approximation errors, while larger deformations lead to more noticeable, yet still minor, effect on the solution fields, as expected from the robust methods,

\item[ii)] dissipation properties are well captured for flows in the transitional regime, matching reference 
results in the context of the 3D Taylor--Green vortex benchmark,
and, finally, 
\item[iii)] that the evolution of small perturbations is robustly and accurately captured as shown in the
Orr--Sommerfeld problem. Additionally, higher polynomial degrees reduce the perturbation energy error per DoF.
\end{enumerate}
A central finding of this work is the distinction between $H(\mathrm{div})$-conformity 
and exact divergence-free velocity approximations. 
Although the velocity approximation space can exactly represent divergence-free solutions of the classical Navier--Stokes system, the splitting formulation and its inherent implicit divergence-free constraint retain a nonzero divergence. 
Within the scheme, Leray projection reduces these divergence errors and proves essential for recovering the 
expected higher-order convergence rates. Similar observations were made regarding the $L^2$-conforming 
equivalent~\cite{still2026}. However, numerical experiments further showed that the divergence continues to 
decrease under temporal refinement even when velocity and pressure errors are dominated by spatial discretization. This observation 
indicates that mass conservation depends on the time step beyond its influence on solution accuracy alone. 
Leray projection applied to the previous time steps' velocities allows enforcing consistent boundary conditions 
at $t^{n+1}$, while it enforces incompressibility similar to a penalty approach with a parameter 
$\mathcal{O}(\nicefrac{1}{\Delta t})$.

These findings support the use of consistent splitting with Raviart–Thomas elements as a practical approach for accurate 
incompressible flow simulation, including underresolved turbulence, where the scheme represents an implicit large eddy simulation approach. Identifying residual divergence remains an important quantity to 
monitor, and exactly divergence-free velocity fields cannot be achieved without additional measures taken~\cite{PiatkowskiBastian2019}. 
Further work could quantify the performance of the method performance in turbulent and multiphase flows, comparing the 
approximation properties and/or computational time relative to coupled formulations and projection schemes.

\section{Acknowledgements}
Parts of the experiments for this publication were performed on the HPC cluster Elysium of the Ruhr University Bochum, subsidised by the DFG (INST 213/1055-1). Additionally,
this work received support by 
the German Federal Ministry of Research, Technology and Space (BMFTR) through project
``PDExa: Optimized Software Methods for Solving Partial Differential Equations on Exascale Supercomputers'', grant agreement nos.~16ME0637K, 16ME0638, and 16ME0640,
the German research foundation through project
no.~524455704 (``High-Performance Simulation Tools for Hemodynamics''),
the European Union -- NextGenerationEU,
EuroHPC joint undertaking Centre
of Excellence dealii-X, grant agreement no.~101172493, in
conjunction with German national co-funding by the Federal Ministry of Research, Technology and Space (BMFTR)
under the grant agreement number 16HPC112K,
``BREATHE'', an ERC-2020-ADG Project, grant agreement no.~101021526,
and
by the European Union’s Horizon Europe research and innovation programme
under the Marie Skłodowska-Curie Actions project ``VascularROM'' (grant agreement no.~101209352).

\bibliographystyle{unsrtnat} 
\bibliography{references}

\end{document}